\documentclass[11pt]{amsart}

\usepackage[utf8]{inputenc}
\usepackage[T1]{fontenc}
\usepackage{amsmath,amssymb,amsfonts,newtxtext,mathtools}
\usepackage{enumitem}
\usepackage{booktabs}
\usepackage[margin=1.15in]{geometry}
\usepackage[colorlinks=true,linkcolor=blue,citecolor=blue]{hyperref}

\allowdisplaybreaks
\numberwithin{equation}{section}

\newtheorem{theorem}{Theorem}[section]
\newtheorem{proposition}[theorem]{Proposition}
\newtheorem{lemma}[theorem]{Lemma}
\newtheorem{corollary}[theorem]{Corollary}
\newtheorem{definition}[theorem]{Definition}
\theoremstyle{remark}
\newtheorem{remark}[theorem]{Remark}

\newcommand{\Lc}{\mathcal{L}}
\newcommand{\C}{\mathbb{C}}
\newcommand{\N}{\mathbb{N}}
\newcommand{\D}{\mathbb{D}}
\newcommand{\lao}{\lambda_0(A)}
\newcommand{\laone}{\lambda_1(A)}
\newcommand{\lap}{\lambda_p(A)}
\newcommand{\Th}{\Theta}
\newcommand{\norm}[3]{{\left\vert\kern-0.25ex\left\vert #1
    \right\vert\kern-0.25ex\right\vert}_{#2,#3}}

\begin{document}

\title[Cauchy Product Operators on Smooth Sequence Spaces]
{Spectra and Dynamics of Cauchy Product Operators on Smooth Sequence Spaces of Finite Type}

\author{Ersin K\i zgut}
\address{Independent Researcher\\46022 Valencia, Spain}
\email{ersinkizgut@gmail.com}
\date{\today}

\subjclass[2020]{Primary 47A10; Secondary 47B35, 47B37, 46A45, 47A35}
\keywords{Cauchy product operators, Smooth sequence spaces of finite type, Spectrum, Fr\'echet space}

\begin{abstract}
We study Cauchy product operators on non-normable smooth Köthe echelon spaces $\lambda_p(A)$ of finite type at orders $\{0\} \cup [1,\infty]$. For symbols analytic beyond the radius determined by the defining matrix, we describe the ordinary and Waelbroeck spectra, together with their residual and continuous parts. The spectral picture reflects two distinct root-growth parameters of the matrix and the nuclearity of the underlying space. While continuity can depend on the order through cancellation, compactness is order-independent, and every nonzero compact Cauchy product operator forces nuclearity. Examples, including symbols in the Wiener algebra at the critical unit radius, show that the symbol-radius restriction is essential. We also obtain results on power boundedness, mean ergodicity, and supercyclicity.
\end{abstract}

\maketitle

\section{Introduction}

For a complex sequence $\theta=(\theta_j)_{j\geqslant 1}$, the Cauchy
product operator $T_\theta$ on $\C^{\N}$ is defined by
\[
  (T_\theta x)_i=\sum_{j=1}^{i}\theta_j x_{i-j+1},
  \quad i\geqslant 1.
\]
The matrix representation of $T_\theta$ in the canonical coordinates is
\[
  \begin{pmatrix}
    \theta_1 & 0        & 0        & 0        & \cdots \\
    \theta_2 & \theta_1 & 0        & 0        & \cdots \\
    \theta_3 & \theta_2 & \theta_1 & 0        & \cdots \\
    \theta_4 & \theta_3 & \theta_2 & \theta_1 & \cdots \\
    \vdots   & \vdots   & \vdots   & \vdots   & \ddots
  \end{pmatrix}.
\]
Thus $T_\theta$ is a lower triangular Toeplitz operator with formal
symbol $\Th(z)=\sum_{j\geqslant 1}\theta_j z^{j-1}$.
Continuity and compactness of Cauchy product operators between nuclear
Köthe spaces and nuclear smooth sequence spaces of finite type,
as well as the corresponding questions for their transposes, were
studied in \cite{UY2019}. Continuity, compactness and tameness of
triangular Toeplitz operators between Köthe spaces and power series
spaces were considered in \cite{D2024}. Power boundedness of convolution
operators on power series spaces and topologizability of related
Toeplitz operators were investigated in \cite{D2026}. In these works,
the power series spaces are defined by order-one seminorms. On spaces
of holomorphic functions, Fredholmness, semi-Fredholmness and
invertibility of Toeplitz operators were studied in \cite{Jasiczak2023}.

Smooth sequence spaces were introduced by Terzioğlu \cite{T1969}. See also \cite{T1973,T1975} and Kocatepe \cite{Koc85,Koc88,KN1989}. The effect of nuclearity on the spectrum of the Cesàro operator was studied on smooth sequence spaces of finite type in \cite{K2019a} and on strong duals of smooth sequence spaces of infinite type in \cite{K2019b}. For weighted shifts on Köthe echelon spaces at different orders, we refer to \cite{KalmesSantacreu2023}.

In this paper, let $A=(a_n(i))_{n,i\in\N}$ be a strictly positive
Köthe matrix. We assume that each row is decreasing and tends to zero,
and that for every $n$ there exist $m>n$ and $C>0$ such that
\[
  a_n(i)\leqslant C a_m(i)^2, \quad i\in\N.
\]
These are the standing assumptions on the matrix defining our smooth
sequence spaces of finite type. For each $p\in\{0\}\cup[1,\infty]$,
we consider the Köthe echelon space $\lap$ associated with this same
matrix $A$. The spaces and their defining seminorms are described in
Section~\ref{sec:prelim}. Unlike \cite{UY2019}, we do not assume nuclearity.

Section~\ref{sec:cont} characterizes continuity and compactness across all orders. At orders $p\in\{0,1,\infty\}$, continuity of $T_\theta$ is equivalent to $\theta\in\laone$, whereas on $\lambda_2(A)$ sign cancellation allows continuous operators outside this class; by contrast, every nonzero compact $T_\theta$ forces nuclearity of $\lap$, so compactness is independent of the order. In Section~\ref{sec:spec}, for symbols whose radius of convergence exceeds the upper root parameter $R_A\in\{0,1\}$, we determine the ordinary, Waelbroeck, residual, and continuous spectra in terms of $R_A$, the lower root parameter $r_A\in\{0,1\}$, and the nuclearity of $\lap$, and prove sharpness of the condition $R_\Th>R_A$ at both values of $R_A$. At the critical unit radius $R_\Th=R_A=1$, we further show that boundary regularity in the Wiener or disk algebra preserves the Waelbroeck spectrum while the ordinary-spectrum dichotomy fails inside the Wiener algebra in both nuclear and non-nuclear settings. Section~\ref{sec:dyn} treats power boundedness, including a characterization on $\lambda_2(A)$ via the unit ball of $H^\infty(\D)$ when $r_A=1$, together with uniform mean ergodicity and the absence of supercyclicity.

\section{Preliminaries}\label{sec:prelim}

Throughout, $\N=\{1,2,\dots\}$ and the scalar field is $\C$.
For a locally convex space $E$, $\Lc(E)$ denotes its continuous linear
operators; $\Lc_b(E)$ has the topology of uniform convergence on bounded
subsets of $E$.

A matrix $A=(a_n)_{n\in\N}$ of nonnegative sequences is called a Köthe matrix if
\begin{enumerate}[label=\normalfont(K\arabic*)]
\item $0 \leqslant a_n(i)\leqslant a_{n+1}(i)$ for all $i, n \in\N$.
\item For all $i \in \N$ there exists $n\in \N$ such that $a_n(i)>0$.
\end{enumerate}
For $1\leqslant p<\infty$, define
\[
\lambda_p(A)=\left\{x\in\C^\N:
 \norm{x}{p}{n} =\left(\sum_{i=1}^{\infty}|a_n(i)x_i|^p\right)^{1/p}
 <\infty, \, \forall n \in \N \right\}.
\]
For $p=\infty$,
\[
\lambda_\infty(A)=\{x\in\C^\N:\norm{x}{\infty}{n} =\sup_i a_n(i)|x_i|<\infty,\, \forall n \in \N\},
\]
and for $p=0$ one has
\[
\lao=\{x\in\C^\N:a_n(i)|x_i|\xrightarrow[i]{}0,\,
\forall n \in \N\},\quad \norm{x}{0}{n}=\norm{x}{\infty}{n}.
\]
These are Fr\'echet spaces; see~\cite[Section~27]{MeiseVogt1997}.
Their defining seminorms are increasing in $n$. A Köthe matrix $A$ is said to be a \emph{$G_1$-matrix} if it satisfies
\begin{enumerate}[label=\normalfont(G1-\arabic*)]
\item $0<a_n(i+1)\leqslant a_n(i)$ for every $i, n \in \N$.
\item For all $n \in \N$ there exist $m>n$ and $C>0$ such that
$a_n(i)\leqslant C a_m(i)^2$ for all $i \in \N$.
\end{enumerate}
In this case, the associated Köthe space $\lap$, $p \in \{0\} \cup [1,\infty]$, is called a \emph{smooth sequence space of finite type} or a \emph{$G_1$-space}.

For $p=0$, the implication from non-normability to the vanishing
of every row, together with the identification of the normable
case with $c_0$, is given in
\cite[Proposition~1]{K2019a}. We record the corresponding characterization for all orders.

\begin{proposition}\label{prop:G1-normability}
Let $A$ be a $G_1$-matrix and let $p\in\{0\}\cup[1,\infty]$.
Then, the following statements are equivalent.
\begin{enumerate}[label=\normalfont(\arabic*)]
\item $\lap$ is non-normable.
\item $a_n(i)\xrightarrow[i]{} 0$ for every $n\in\N$.
\end{enumerate}
In the normable case, $\lap$ coincides
algebraically and topologically with $c_0$ if $p=0$, and with
$\ell^p$ if $1\leqslant p\leqslant\infty$.
\end{proposition}

\begin{proof}
Suppose that some row does not tend to zero. By (G1-1),
there exist $m\in\N$ and $c>0$ such that
\[
  0<c\leqslant a_m(i)\leqslant a_m(1),
  \quad
  a_n(i)\leqslant \frac{a_n(1)}{c}\,a_m(i),
  \quad i, n\in\N.
\]
The second inequality gives
\[
  \norm{x}{p}{n}
  \leqslant \frac{a_n(1)}{c}\,\norm{x}{p}{m},
  \quad x\in\lap,\ n\in\N,
\]
so $\norm{\cdot}{p}{m}$ generates the topology of $\lap$.
The bounds on $a_m$ give $\lap=\ell^p$ for
$1\leqslant p\leqslant\infty$, with equivalent norms.
For $p=0$, the same bounds give $a_m(i)x_i\to0$ if and only if $x_i\to0$,
and the row comparison shows that testing the $m$-th row suffices.
Thus $\lap=c_0$, with equivalent norms.

Conversely, suppose that $\lap$ is normable. Since its defining
norms are increasing, some $\norm{\cdot}{p}{m}$ generates its
topology. By (G1-2), choose $n>m$ and $C>0$ such that
$a_m(i)\leqslant C a_n(i)^2$ for every $i$. There exists $D>0$
such that $\norm{x}{p}{n}\leqslant D\norm{x}{p}{m}$ for every
$x\in\lap$. Applying this estimate to $e_i$ gives
$a_m(i)\leqslant C a_n(i)^2 \leqslant CD^2 a_m(i)^2$, hence
\[
\inf_{i\in\N}a_m(i)\geqslant \frac{1}{CD^2}>0.
\]
Thus not every row tends to zero.
\end{proof}

Henceforth, we shall be concerned exclusively with the non-normable case. Every $G_1$-matrix in the remainder of the paper is assumed to satisfy
\begin{equation}\label{eq:G1limit}
  \lim_{i\to\infty}a_n(i)=0, \quad \forall n\in\N.
\end{equation}

Let $e_i$ denote the coordinate vectors and $P_Nx=\sum_{i=1}^{N}x_ie_i$.

\begin{lemma}\label{lem:order-spaces}
For a $G_1$-matrix $A$, the following statements hold.
\begin{enumerate}[label=\normalfont(\arabic*)]
\item $\lambda_\infty(A)=\lao$ algebraically and topologically.
\item $c_{00}$ is dense in $\lap$.
\item $\lap$ is Fr\'echet--Schwartz and Montel.
\end{enumerate}
\end{lemma}

\begin{proof}
Fix $n\in\N$ and choose $m>n$ and $C>0$ as in (G1-2).
By~\eqref{eq:G1limit},
\[
  \frac{a_n(i)}{a_m(i)}\leqslant C a_m(i) \xrightarrow[i]{} 0.
\]
Hence, for $x\in\lambda_\infty(A)$,
\[
  a_n(i)|x_i|
  \leqslant C a_m(i)\norm{x}{\infty}{m} \xrightarrow[i]{} 0.
\]
Thus $\lambda_\infty(A)\subseteq\lao$. The reverse inclusion follows
from the boundedness of every null sequence. The defining seminorms
agree on the two spaces, which proves (1).

To prove (2), fix $x\in\lap$ and $n\in\N$. If $1\leqslant p<\infty$,
then
\[
\norm{x-P_Nx}{p}{n}
  =\left(\sum_{i>N}|a_n(i)x_i|^p\right)^{1/p}
  \xrightarrow[N]{} 0,
\]
since $\sum_{i=1}^{\infty}|a_n(i)x_i|^p$ converges.
If $p=0$ or $p=\infty$, then $a_n(i)|x_i|\xrightarrow[i]{} 0$,
by definition for $p=0$ and by (1) for $p=\infty$. Hence
\[
  \norm{x-P_Nx}{p}{n}=\sup_{i>N}a_n(i)|x_i| \xrightarrow[N]{} 0.
\]
Thus $P_Nx\to x$ in $\lap$. Since $P_Nx\in c_{00}$ for every $N$,
this proves (2).

For (3), define the Banach spaces
\[
  E_{n,p}=
  \begin{cases}
    \ell^p(a_n), & 1\leqslant p<\infty,\\
    c_0(a_n), & p=0\text{ or }p=\infty,
  \end{cases}
\]
with norms $\norm{\cdot}{p}{n}$, where
$c_0(a_n)=\{x:a_n(i)|x_i|\to 0\text{ as }i\to\infty\}$.
These are the completions of $\lap$ with respect to $\norm{\cdot}{p}{n}$,
since $c_{00}\subseteq\lap$ is dense in each $E_{n,p}$.

For the index $m$ chosen above for $n$, the linking map
$E_{m,p}\to E_{n,p}$, under the coordinatewise isometries
$x\mapsto(a_k(i)x_i)_{i\in\N}$ for $k=m,n$, becomes the diagonal
operator $D_{n,m}$ on $\ell^p$ or $c_0$ with entries
$a_n(i)/a_m(i)$. The operator $P_ND_{n,m}$ has finite rank and
\[
  \|D_{n,m}-P_ND_{n,m}\|
  \leqslant \sup_{i>N}\frac{a_n(i)}{a_m(i)}
  \xrightarrow[N]{} 0.
\]
Hence the linking map is compact. Since such an $m$ exists for
every $n$, $\lap$ is Fr\'echet--Schwartz and therefore Montel.
This proves (3).
\end{proof}

For $p=0$, the equivalence between nuclearity and summability
of every row is given in \cite[Proposition~5]{K2019a}.

\begin{lemma}\label{lem:nuclear-criteria}
For $p \in \{0\} \cup [1,\infty]$ and the $G_1$-matrix $A$, the following statements are equivalent.
\begin{enumerate}[label=\normalfont(\arabic*)]
\item $\lap$ is nuclear.
\item $\sum_i a_n(i)<\infty$ for every $n \in \N$.
\item For each $n \in \N$ there exists $m>n$ such that
\begin{equation}\label{eq:nuc}
\sup_i\frac{i\,a_n(i)}{a_m(i)}<\infty.
\end{equation}
\end{enumerate}
Consequently, nuclearity is independent of the order.
\end{lemma}

\begin{proof}
The Grothendieck--Pietsch criterion gives
\[
\forall n\ \exists m>n:\quad
\sum_i\frac{a_n(i)}{a_m(i)}<\infty;
\]
see~\cite[Theorem~28.15]{MeiseVogt1997}.
Here this criterion is the same at each order. Indeed, the canonical
linking maps are positive diagonal maps on $\ell^p$ or $c_0$.
Such a diagonal with entries $d_i\geqslant0$ is nuclear if and only if
$\sum_i d_i<\infty$. Sufficiency follows from its coordinate
representation. For necessity, a nuclear representation
$D=\sum_j\varphi_j\otimes y_j$ gives
\[
\sum_{i=1}^{N}d_i
=\left|\sum_j\varphi_j(P_Ny_j)\right|
\leqslant\sum_j\|\varphi_j\|\,\|y_j\|,
\]
since $\|P_N\|=1$. Let $N$ increase.

The ratio criterion implies
\[
\sum_i a_n(i)\leqslant a_m(1) \sum_i \frac{a_n(i)}{a_m(i)}<\infty.
\]
Assume (2) and choose $m>n$, $C>0$ with $a_n\leqslant C a_m^2$.
Monotonicity gives
\[
\frac{i a_n(i)}{a_m(i)}\leqslant C i a_m(i)
\leqslant C\sum_{j=1}^{i}a_m(j),
\]
so (3) holds. Finally, assume (3) and fix $n\in\N$. By~\eqref{eq:nuc}, there exist
$m>n$ and $C_1>0$ such that
\[
  \frac{i\,a_n(i)}{a_m(i)}\leqslant C_1,
  \quad i\in\N.
\]
Applying~\eqref{eq:nuc} to $m$, choose $r>m$ and $C_2>0$ such that
\[
  \frac{i\,a_m(i)}{a_r(i)}\leqslant C_2,
  \quad i\in\N.
\]
Multiplying the two bounds gives
\[
  \frac{a_n(i)}{a_r(i)}
  =\frac{a_n(i)}{a_m(i)}\,\frac{a_m(i)}{a_r(i)}
  \leqslant \frac{C_1C_2}{i^2},
  \quad i\in\N.
\]
Thus $\sum_{i=1}^{\infty}a_n(i)/a_r(i)<\infty$. Since $n$ was
arbitrary, the ratio criterion gives (1).
\end{proof}

\begin{corollary}\label{cor:nuclear-orders}
Let $A$ be a $G_1$-matrix. Then, the following statements are equivalent.
\begin{enumerate}[label=\normalfont(\arabic*)]
\item $\lambda_0(A)$ is nuclear.
\item The spaces $\lambda_p(A)$,
$p\in\{0\}\cup[1,\infty]$, coincide algebraically and topologically.
\item $\lambda_p(A)=\lambda_0(A)$ as sets for some
$1\leqslant p<\infty$.
\item $\boldsymbol1\in\lambda_p(A)$ for some
$1\leqslant p<\infty$.
\end{enumerate}
When these conditions hold, every $\lambda_p(A)$ is nuclear and
$\boldsymbol1\in\lambda_p(A)$ at every order.
\end{corollary}

\begin{proof}
(1)$\Rightarrow$(2).
For every $1\leqslant p<\infty$,
\[
\lambda_1(A)\subseteq\lambda_p(A)
\subseteq\lambda_\infty(A)=\lambda_0(A),
\quad
\norm{x}{\infty}{n}\leqslant \norm{x}{p}{n}\leqslant \norm{x}{1}{n}.
\]
By nuclearity, for each $n$ there exists $m>n$ such that
\[
K_n:=\sum_{i=1}^{\infty}\frac{a_n(i)}{a_m(i)}<\infty.
\]
For $x\in\lambda_\infty(A)$,
\[
\norm{x}{1}{n} =\sum_{i=1}^{\infty}
\frac{a_n(i)}{a_m(i)}\,a_m(i)|x_i| \leqslant K_n \norm{x}{\infty}{m}.
\]
Thus all the spaces coincide algebraically and topologically.

(2)$\Rightarrow$(3) is immediate.

(3)$\Rightarrow$(4).
By \eqref{eq:G1limit},
$
a_n(i)\xrightarrow[i]{}0,
\, n\in\N,
$
so $\boldsymbol1\in\lambda_0(A)=\lap$.

(4)$\Rightarrow$(1).
Let $1\leqslant p<\infty$ satisfy
$\boldsymbol1\in\lap$. Then
\[
\sum_{i=1}^{\infty}a_n(i)^p<\infty,
\quad n\in\N.
\]
Fix $n \in \N$ and choose an integer $s \geqslant1$ with $2^s\geqslant p$.
Iteration of (G1-2) gives $m>n$ and $D>0$ such that
\[
a_n(i)\leqslant D a_m(i)^{2^s},
\quad i\in\N.
\]
Since $a_m(i)\leqslant a_m(1)$,
\[
\sum_{i=1}^{\infty}a_n(i)
\leqslant
D a_m(1)^{2^s-p}
\sum_{i=1}^{\infty}a_m(i)^p
<\infty.
\]
Lemma~\ref{lem:nuclear-criteria} yields nuclearity.

Finally, (2) transfers nuclearity to every order, while
$\boldsymbol1\in\lambda_0(A)$ gives the remaining assertion.
\end{proof}

A linear operator on $\lap$ is compact if it maps some neighborhood of
zero into a relatively compact subset of $\lap$.

\begin{lemma}\label{lem:G1cont}
Let $A$ be a $G_1$-matrix, let $p\in\{0\}\cup[1,\infty]$, and let $T:\lap\to\lap$ be linear.
For each $n\in\N$, let $E_{n,p}$ be the completion of $\lap$ with
respect to $\norm{\cdot}{p}{n}$. Then the following statements hold.
\begin{enumerate}[label=\normalfont(\arabic*)]
\item $T$ is continuous if and only if, for every $n$, there exist
$m\geqslant n$ and $C>0$ such that
$\norm{Tx}{p}{n}\leqslant C\norm{x}{p}{m}$ for every $x\in\lap$.

\item $T$ is compact if and only if there exists $m$ such that, for
every $n$, the map $T:\lap\to E_{n,p}$ has a compact linear extension
$T_{m,n}:E_{m,p}\to E_{n,p}$. Each extension is unique.

\item $T$ is compact if and only if there exists $m$ such that, for
every $n$, there is $C_n>0$ with
$\norm{Tx}{p}{n}\leqslant C_n\norm{x}{p}{m}$ for every $x\in\lap$.
\end{enumerate}
\end{lemma}

\begin{proof}
\emph{Continuity.}
If $T$ is continuous, then for each $n$ the seminorm
$x\mapsto\norm{Tx}{p}{n}$ is bounded by a constant times the maximum
of finitely many defining norms. Since the defining norms increase
with their index, this maximum is bounded by $\norm{x}{p}{m}$ for
some $m\geqslant n$. Conversely, the estimates in (1) give continuity.

\smallskip
\noindent\emph{Compactness.}
Let $U_m=\{x\in\lap:\norm{x}{p}{m}\leqslant 1\}$.
If $T$ is compact, then $T(\delta U_m)$ is relatively compact for
some $m$ and $\delta>0$. Thus $T(U_m)$ is bounded in $\lap$, and
homogeneity gives the estimates in (3). Conversely, these estimates
make $T(U_m)$ bounded in $\lap$. Since $\lap$ is Montel by
Lemma~\ref{lem:order-spaces}, $T(U_m)$ is relatively compact.
This proves (3).

To prove (2), assume first that the estimates in (3) hold.
By density of $\lap$ in $E_{m,p}$ and completeness of $\lap$,
the operator $T$ extends uniquely to a continuous linear map
$\widehat T:E_{m,p}\to\lap$ satisfying
\[
  \norm{\widehat T u}{p}{n}
  \leqslant C_n\|u\|_{E_{m,p}},
  \quad u\in E_{m,p},\ n\in\N.
\]
The image under $\widehat T$ of the unit ball of $E_{m,p}$ is
bounded in $\lap$ and hence relatively compact. Composing
$\widehat T$ with the canonical inclusion $\lap\to E_{n,p}$
gives the compact extension $T_{m,n}$. Its uniqueness follows
from density.

Conversely, if the extensions in (2) exist for a common $m$, then
\[
  \norm{Tx}{p}{n}
  \leqslant \|T_{m,n}\|\norm{x}{p}{m},
  \quad x\in\lap,\ n\in\N.
\]
By (3), $T$ is compact.
\end{proof}

As in the proof of Lemma~\ref{lem:order-spaces}, the map
$x\mapsto(a_n(i)x_i)_i$ identifies $E_{n,p}$ isometrically with
$\ell^p$ for $1\leqslant p<\infty$ and with $c_0$ for
$p\in\{0,\infty\}$.

\begin{lemma}\label{lem:c0an-criterion}
A bounded set $M\subset E_{n,p}$ is relatively compact if and only if
\[
  \lim_{N\to\infty}\sup_{x\in M}
  \|(I-P_N)x\|_{E_{n,p}}=0.
\]
\end{lemma}

\begin{proof}
In either case, the expression inside the supremum over $M$ is
$\|(I-P_N)x\|_{E_{n,p}}$. The coordinate description of $E_{n,p}$
gives $\|I-P_N\|\leqslant 1$ and $(I-P_N)x\to 0$ for every
$x\in E_{n,p}$.

Suppose that $M$ is relatively compact, and fix $\varepsilon>0$.
Choose a finite $\varepsilon/2$-net for $M$. For all sufficiently
large $N$, the tail of every net point has norm less than
$\varepsilon/2$. If $y$ is a net point within $\varepsilon/2$ of
$x\in M$, then
\[
  \|(I-P_N)x\|_{E_{n,p}}
  \leqslant \|x-y\|_{E_{n,p}}+\|(I-P_N)y\|_{E_{n,p}}
  <\varepsilon.
\]
Thus the tails tend to zero uniformly on $M$.

Conversely, suppose that the tails tend to zero uniformly on $M$.
Given $\varepsilon>0$, choose $N$ so that
$\|x-P_Nx\|_{E_{n,p}}<\varepsilon/2$ for every $x\in M$.
Since $P_N(M)$ is bounded and lies in a finite-dimensional subspace,
it has a finite $\varepsilon/2$-net. The same points form an
$\varepsilon$-net for $M$. Hence $M$ is totally bounded, and
completeness of $E_{n,p}$ makes its closure compact.
\end{proof}

\begin{remark}\label{rem:finite-order-tails}
For $1\leqslant p<\infty$, uniform coordinate decay in $\ell^p$
alone does not imply relative
compactness. The vectors
$u^{(k)}=2^{-k/p}\boldsymbol1_{\{2^k+1,\dots,2^{k+1}\}}$
have norm one and uniform coordinate decay, whereas
$\|u^{(k)}-u^{(\ell)}\|_p=2^{1/p}$ for $k\neq\ell$.
\end{remark}

For $\theta\in\C^\N$, the formal symbol of $T_\theta$ is
$\Th(z)=\sum_{j=1}^{\infty}\theta_jz^{j-1}$, with radius of convergence
$R_\Th\in[0,\infty]$. Finite rearrangement gives
\[
T_\theta T_\eta=T_{\theta*\eta},\quad
T_\theta^k=T_{\theta^{*k}},\quad \theta^{*0}=e_1.
\]
These identities restrict to $\lap$ whenever the operators preserve $\lap$.
For the forward shift $S=T_{e_2}$, monotonicity gives
$\norm{Sx}{p}{n}\leqslant \norm{x}{p}{n}$ at every order.

For $r>0$, put $D_r=\{z:|z|<r\}$; for $r\geqslant0$, put
$\overline D_r=\{z:|z|\leqslant r\}$. Thus $D_1=\D$ and
$\overline D_0=\{0\}$. Put $D_\infty=\C$.

\begin{definition}\label{def:root-parameters}
For a $G_1$-matrix $A$, we define
\begin{align}
	R_A &= \sup_n\limsup_{i\to\infty} a_n(i)^{1/i},\label{eqn:RA} \\
	r_A &= \sup_n\liminf_{i\to\infty} a_n(i)^{1/i},\label{eqn:ra} \\
	L &= \sup_n\limsup_{i\to\infty}\frac{a_n(i+1)}{a_n(i)},\label{eqn:L}
\end{align}
where each belongs to $[0,1]$. Furthermore, $A$ is said to satisfy~\eqref{eqn:widetildeEL} if
\begin{equation}\label{eqn:widetildeEL}\tag{$\widetilde E_L$}
	\forall r\in(0,L)\ \exists n:\quad
	\sum_{i=1}^{\infty}\frac{r^{i-1}}{a_n(i)}<\infty.
\end{equation}
For $L=0$ the condition is vacuous.
\end{definition}

\begin{lemma}\label{lem:root-parameters}
Let $\lap$ be a $G_1$-space. Then, the following statements hold.
\begin{enumerate}[label=\normalfont(\arabic*)]
\item $R_A,r_A\in\{0,1\}$.
\item $r_A\leqslant R_A\leqslant L$.
\item If $R_A=0$, then $\lap$ is nuclear.
\item If~\eqref{eqn:widetildeEL} holds, then $L\in\{0,1\}$ and $r_A=R_A=L$.
\end{enumerate}
\end{lemma}

\begin{proof}
(1) Fix $n$ and choose $m>n$ and $C>0$ such that
$a_n(i)\leqslant C a_m(i)^2$ for every $i$. Then
\[
a_n(i)^{1/i}\leqslant C^{1/i}
\left(a_m(i)^{1/i}\right)^2,
\quad C^{1/i}\xrightarrow[i]{}1.
\]
Consequently,
\[
\begin{aligned}
\limsup_{i\to\infty}a_n(i)^{1/i}
&\leqslant
\left(\limsup_{i\to\infty}a_m(i)^{1/i}\right)^2
\leqslant R_A^2,\\
\liminf_{i\to\infty}a_n(i)^{1/i}
&\leqslant
\left(\liminf_{i\to\infty}a_m(i)^{1/i}\right)^2
\leqslant r_A^2.
\end{aligned}
\]
Taking suprema over $n$ gives
$
R_A\leqslant R_A^2,
\,
r_A\leqslant r_A^2.
$
Since $0<a_n(i)\leqslant a_n(1)$, one has
$
0\leqslant r_A\leqslant R_A\leqslant 1.
$
It follows that $R_A,r_A\in\{0,1\}$.

(2) Clearly,
$
r_A
=\sup_n\liminf_{i\to\infty}a_n(i)^{1/i}
\leqslant
\sup_n\limsup_{i\to\infty}a_n(i)^{1/i}
=R_A.
$
Fix $n$ and $t>L$. Since
\[
\limsup_{i\to\infty}\frac{a_n(i+1)}{a_n(i)}
\leqslant L<t,
\]
there exists $N$ such that for $i \geqslant N$,
\[
\frac{a_n(i+1)}{a_n(i)}\leqslant t.
\]
Hence, for $i>N$,
\[
a_n(i)
=a_n(N)\prod_{k=N}^{i-1}
\frac{a_n(k+1)}{a_n(k)}
\leqslant a_n(N)t^{i-N}.
\]
Taking $i$-th roots gives
$
a_n(i)^{1/i}
\leqslant a_n(N)^{1/i}t^{1-N/i}
\xrightarrow[i]{}t,
$
so
$
\limsup_{i\to\infty}a_n(i)^{1/i}\leqslant t.
$
Taking the supremum over $n$ and then letting $t\downarrow L$
gives $R_A\leqslant L$.

(3) If $R_A=0$, then, for every $n$,
$
\limsup_{i\to\infty} a_n(i)^{1/i}=0<1.
$
The root test gives
\[
\sum_{i=1}^{\infty}a_n(i)<\infty,
\]
and Lemma~\ref{lem:nuclear-criteria} yields nuclearity.

(4) Assume~\eqref{eqn:widetildeEL}. By monotonicity and (2),
$0\leqslant r_A\leqslant R_A\leqslant L\leqslant 1$.
If $L=0$, then $r_A=R_A=0$. If $L>0$, fix $0<r<L$ and choose $n$ such that
\[
K:=\sum_{i=1}^{\infty}\frac{r^{i-1}}{a_n(i)}<\infty.
\]
Then $r^{i-1}\leqslant K a_n(i)$ for every $i$, so
\[
r_A\geqslant\liminf_{i\to\infty}a_n(i)^{1/i}
\geqslant\lim_{i\to\infty}K^{-1/i}r^{(i-1)/i}=r>0.
\]
By (1), $r_A=1$, hence $1=r_A\leqslant R_A\leqslant L\leqslant 1$.
\end{proof}

\begin{remark}\label{rem:root-converse}
The converse of Lemma~\ref{lem:root-parameters}(3) fails.
Indeed, let $a_n(i)=\exp(-\sqrt{i}/n)$. The rows decrease to zero,
the weights increase with $n$, and $a_n(i)=a_{2n}(i)^2$.
Thus $A$ is a $G_1$-matrix.
For each $n$, we have $a_n(i)\leqslant i^{-2}$ for all sufficiently
large $i$, so Lemma~\ref{lem:nuclear-criteria} gives nuclearity of
$\lap$. On the other hand,
\[
  a_n(i)^{1/i}=\exp\!\left(-\frac{1}{n\sqrt{i}}\right)
  \xrightarrow[i]{} 1
 \]
for every $n$. Hence $r_A=R_A=1$.
\end{remark}

\section{Continuity, Compactness, and Invertibility}\label{sec:cont}

\begin{lemma}\label{lem:weighted-young}
Let $\lap$ be a $G_1$-space. Then, for each $n$ there exist $m>n$ and $C>0$ such that
\[
\norm{T_\theta x}{p}{n}\leqslant
C \norm{\theta}{1}{m} \, \norm{x}{p}{m},
\quad \theta\in\laone,\, x\in\lap.
\]
Thus $\theta\in\laone$ defines a continuous Cauchy product operator for all $p \in \{0\}\cup [1,\infty]$. Its operator series
$\sum_{j\geqslant 1}\theta_jS^{j-1}$ converges to $T_\theta$ in $\Lc_b(\lap)$.
\end{lemma}

\begin{proof}
Fix $n$ and choose $m>n$ and $C>0$ as in (G1-2).
For $1\leqslant j\leqslant i$, monotonicity gives
\[
a_n(i) \leqslant C a_m(i)^2 \leqslant C a_m(j)a_m(i-j+1).
\]
Thus, with
$
u_j=a_m(j)|\theta_j|,
\,
v_k=a_m(k)|x_k|,
$
we have
\[
a_n(i)|(T_\theta x)_i|
\leqslant
\sum_{j=1}^{i}a_n(i)|\theta_j||x_{i-j+1}|
\leqslant
C\sum_{j=1}^{i}u_jv_{i-j+1}
=C(u*v)_i.
\]
For $1\leqslant p<\infty$, Young's inequality yields
\[
\norm{T_\theta x}{p}{n}
\leqslant C\|u*v\|_p
\leqslant C\|u\|_1\|v\|_p
=C\norm{\theta}{1}{m}\norm{x}{p}{m}.
\]
At orders zero and infinity, the same argument gives
\[
\sup_i a_n(i)|(T_\theta x)_i|
\leqslant C\|u\|_1\|v\|_\infty
=C\norm{\theta}{1}{m}\norm{x}{\infty}{m}.
\]
Since $n$ is arbitrary,
\[
T_\theta x\in
\begin{cases}
\lambda_p(A),&1\leqslant p<\infty,\\
\lambda_\infty(A)=\lao,&p=0,\infty.
\end{cases}
\]
These estimates prove continuity at every order.

Put $\theta^{(N)}=P_N\theta$. Then
\[
T_{\theta^{(N)}}
=\sum_{j=1}^{N}\theta_jS^{j-1},
\quad
T_\theta-T_{\theta^{(N)}}
=T_{\theta-\theta^{(N)}}.
\]
For every bounded set $B\subset \lap$, the preceding estimate gives
\[
\begin{aligned}
\sup_{x\in B}
\norm{T_\theta x-\sum_{j=1}^{N}\theta_jS^{j-1}x}{p}{n}
&\leqslant
C\norm{\theta-P_N\theta}{1}{m}
\sup_{x\in B}\norm{x}{p}{m}\\
&=
C\left(\sum_{j>N}a_m(j)|\theta_j|\right)
\sup_{x\in B}\norm{x}{p}{m}
\xrightarrow[N]{}0.
\end{aligned}
\]
Hence, in $\Lc_b(\lap)$ one has
$
T_\theta=\sum_{j=1}^{\infty}\theta_jS^{j-1}.
$
\end{proof}

\begin{lemma}\label{lem:partial-sums}
Let $A$ be a $G_1$-matrix. For $\theta\in\C^\N$, define
$
s_i=\sum_{j=1}^{i}|\theta_j|.
$
Then the following statements are equivalent.
\begin{enumerate}[label=\normalfont(\arabic*)]
\item $\theta\in\laone$.
\item $(s_i)_i\in\lao$.
\end{enumerate}
\end{lemma}

\begin{proof}
Fix $n$ and choose $m>n$ and $C>0$ such that
$a_n(i)\leqslant C a_m(i)^2$ for every $i$.

Suppose first that $\theta\in\laone$. Since $a_m(i)\leqslant a_m(j)$
for $j\leqslant i$, we have
\[
  a_n(i)s_i
  \leqslant C a_m(i)\sum_{j=1}^{i}a_m(j)|\theta_j|
  \leqslant C a_m(i)\norm{\theta}{1}{m}.
\]
The right-hand side tends to zero by~\eqref{eq:G1limit}.
Since $n$ was arbitrary, $(s_i)_i\in\lao$.

Conversely, suppose that $(s_i)_i\in\lao$ and put
$K=\sup_{i\geqslant1}a_m(i)s_i<\infty$. By Abel summation,
\[
\begin{aligned}
  \sum_{i=1}^{N}a_n(i)|\theta_i|
  &\leqslant C\sum_{i=1}^{N}a_m(i)^2|\theta_i|
  = C a_m(N)^2s_N
     +C\sum_{i=1}^{N-1}
        \bigl(a_m(i)^2-a_m(i+1)^2\bigr)s_i\\
  &\leqslant CK\left(
      a_m(N)+2\sum_{i=1}^{N-1}\bigl(a_m(i)-a_m(i+1)\bigr)
      \right) \leqslant 2CKa_m(1).
\end{aligned}
\]
Indeed, $a_m(i)s_i\leqslant K$ and
$a_m(i)+a_m(i+1)\leqslant 2a_m(i)$ give the penultimate
inequality, and the sum telescopes. Letting $N\to\infty$ gives
$\norm{\theta}{1}{n}<\infty$. Since $n$ was arbitrary,
$\theta\in\laone$.
\end{proof}

For $n,m,N\in\N$, let $B_N^{n,m}(\theta)$ be the lower triangular matrix
\[
(B_N^{n,m}(\theta))_{ik}
=\begin{cases}
\theta_{i-k+1}a_n(i)/a_m(k),&1\leqslant k\leqslant i\leqslant N,\\
0,&k>i.
\end{cases}
\]
For $1\leqslant p\leqslant\infty$, let $\nu_p(B)$ be its finite-dimensional
$\ell^p$ operator norm, and put $\nu_0=\nu_\infty$.
Write also
\[
b_i(n,m)=\sum_{j=1}^{i}|\theta_j|\frac{a_n(i)}{a_m(i-j+1)}.
\]

\begin{theorem}\label{thm:contG1}
Let $A$ be a $G_1$-matrix, and let $p\in \{0\} \cup [1,\infty]$. Then for $\theta\in\C^\N$, the following statements are equivalent.
\begin{enumerate}[label=\normalfont(\arabic*)]
\item $T_\theta\in\Lc(\lap)$.
\item For each $n$ some $m\geqslant n$ satisfies
$\sup_N\nu_p(B_N^{n,m}(\theta))<\infty$.
\end{enumerate}
\end{theorem}

\begin{proof}
For $v\in\C^N$, write
\[
\|v\|_{p,N}=
\begin{cases}
\displaystyle \left(\sum_{k=1}^{N}|v_k|^p\right)^{1/p},
&1\leqslant p<\infty,\\
\displaystyle \max_{1\leqslant k\leqslant N}|v_k|,
&p=0,\infty.
\end{cases}
\]
(1)$\Rightarrow$(2).
Fix $n$ and choose $m\geqslant n$ and $C>0$ such that
$
\norm{T_\theta x}{p}{n}\leqslant C \norm{x}{p}{m},
\, x\in\lap.
$
For $N\in\N$ and $v\in\C^N$, put
\[
x=\sum_{k=1}^{N}\frac{v_k}{a_m(k)}e_k.
\]
Then $\norm{x}{p}{m}=\|v\|_{p,N}$ and
$B_N^{n,m}(\theta)v=(a_n(i)(T_\theta x)_i)_{i=1}^{N}$, so
\[
\|B_N^{n,m}(\theta)v\|_{p,N}
\leqslant \norm{T_\theta x}{p}{n}
\leqslant C\|v\|_{p,N},
\]
and hence
\[
\sup_N\nu_p(B_N^{n,m}(\theta))\leqslant C.
\]
(2)$\Rightarrow$(1).
Fix $n$ and choose $m\geqslant n$ such that
$
C_n:=\sup_N\nu_p(B_N^{n,m}(\theta))<\infty.
$
For $x\in\lap$, define $y=T_\theta x$ by its finite coordinate sums.
For every $N$,
\[
\|(a_n(i)y_i)_{i=1}^{N}\|_{p,N}=
\left\|
B_N^{n,m}(\theta)(a_m(k)x_k)_{k=1}^{N}
\right\|_{p,N} \leqslant
C_n\|(a_m(k)x_k)_{k=1}^{N}\|_{p,N} \leqslant C_n \norm{x}{p}{m}.
\]
Letting $N\to\infty$, we obtain
\[
\begin{cases}
\displaystyle
\left(\sum_{i=1}^{\infty}|a_n(i)y_i|^p\right)^{1/p}
\leqslant C_n \norm{x}{p}{m},
&1\leqslant p<\infty,\\[6pt]
\displaystyle
\sup_i a_n(i)|y_i|
\leqslant C_n \norm{x}{p}{m},
&p=0,\infty.
\end{cases}
\]
Since $n$ is arbitrary, $y\in\lap$ at finite order,
and $y\in\lambda_\infty(A)=\lao$ at orders zero and infinity.
Thus $T_\theta$ preserves $\lap$, and the same estimates prove
its continuity.
\end{proof}

\begin{proposition}\label{prop:endpoint-continuity}
Let $A$ be a $G_1$-matrix,
and let $p\in\{0,1,\infty\}$. Then, the following statements are equivalent.
\begin{enumerate}[label=\normalfont(\arabic*)]
\item $T_\theta\in\Lc(\lambda_p(A))$.
\item For every $n$ there exist $m\geqslant n$ and $C>0$ such that
\begin{equation}\label{eq:contG1}
\sup_i\sum_{j=1}^{i}|\theta_j|
\frac{a_n(i)}{a_m(i-j+1)}\leqslant C.
\end{equation}
\item $\theta\in\laone$.
\item $(\sum_{j=1}^{i}|\theta_j|)_i\in\lao$.
\end{enumerate}
\end{proposition}

\begin{proof}
Lemma~\ref{lem:partial-sums} gives
(3)$\Leftrightarrow$(4).

(3)$\Rightarrow$(2).
Fix $n$ and choose $m>n$ and $C>0$ such that
$a_n\leqslant C a_m^2$.
For $1\leqslant j\leqslant i$, monotonicity gives
$
a_n(i)
\leqslant C a_m(i)^2
\leqslant C a_m(j)a_m(i-j+1).
$
Hence
\[
b_i(n,m)
=\sum_{j=1}^{i}|\theta_j|
\frac{a_n(i)}{a_m(i-j+1)} \leqslant C\sum_{j=1}^{i}a_m(j)|\theta_j|
\leqslant C \norm{\theta}{1}{m},
\]
which proves (2).

(2)$\Rightarrow$(4).
Fix $n$ and choose $r>n$ such that
$
\frac{a_n(i)}{a_r(i)}
\xrightarrow[i]{}0.
$
By (2), there exist $m\geqslant r$ and $C_r>0$ such that
$
b_i(r,m)\leqslant C_r,
\, i\in\N.
$
Since $a_m(i-j+1)\leqslant a_m(1)$,
\[
\frac{a_r(i)s_i}{a_m(1)}
\leqslant b_i(r,m)\leqslant C_r.
\]
Consequently,
\[
a_n(i)s_i
\leqslant
C_r a_m(1)\frac{a_n(i)}{a_r(i)}
\xrightarrow[i]{}0.
\]
Thus $(s_i)_i\in\lao$, proving (4).

It remains to connect these conditions with (1).
For $p=0,\infty$,
$
\nu_p(B_N^{n,m}(\theta))
=\max_{1\leqslant i\leqslant N}b_i(n,m),
$
so Theorem~\ref{thm:contG1} gives
(1)$\Leftrightarrow$(2). For $p=1$, the identity $T_\theta e_1=\theta$ gives
(1)$\Rightarrow$(3), while
Lemma~\ref{lem:weighted-young} gives (3)$\Rightarrow$(1).
\end{proof}

\begin{remark}\label{rem:partial-sum-order}
Let $a_n(i)=i^{-1/n}$ and write $s_i=\sum_{j=1}^{i}|\theta_j|$.
The condition $(s_i)_i\in\lao$ in
Proposition~\ref{prop:endpoint-continuity} cannot be extended to
finite order by replacing $\lao$ with $\lap$.
Indeed, for $\theta=e_1$ we have $T_\theta=I$ at every order, but
$s_i=1$ for every $i$. For each $1\leqslant p<\infty$, choosing
$n\geqslant p$ gives $\sum_{i\geqslant1}a_n(i)^p=\infty$.
Thus $(s_i)_i\notin\lap$ even though $T_\theta$ is continuous.

For $1<p<\infty$, the condition $\theta\in\lap$ is not sufficient
even for $T_\theta$ to map $\lap$ into itself. Indeed, take
$\theta_i=x_i=i^{-1/p}$. Then $\theta,x\in\lap$, since
\[
  \sum_{i\geqslant1}|a_n(i)x_i|^p
  =\sum_{i\geqslant1}i^{-1-p/n}<\infty,
  \quad n\in\N.
\]
For all sufficiently large $i$, restricting the convolution sum
to $i/3\leqslant k\leqslant 2i/3$ gives
$(T_\theta x)_i\geqslant c\,i^{1-2/p}$ for some $c>0$.
Consequently,
\[
  |a_n(i)(T_\theta x)_i|^p
  \geqslant c^p i^{p-2-p/n}.
\]
Choosing $n\geqslant p/(p-1)$ makes the exponent at least $-1$,
so $T_\theta x\notin\lap$.
\end{remark}

\begin{lemma}\label{lem:weighted-finite-sections}
Let $C_N(\theta)$ be the $N\times N$ lower triangular Toeplitz matrix
whose $(i,k)$ entry is $\theta_{i-k+1}$ for $1\leqslant k\leqslant i\leqslant N$
and zero for $k>i$. Then, for every $n,N\in\N$ and
$p\in\{0\}\cup[1,\infty]$,
\[
  \nu_p(B_N^{n,n}(\theta))\leqslant \nu_p(C_N(\theta)).
\]
\end{lemma}

\begin{proof}
First suppose that $1\leqslant p<\infty$. Put $w_i=a_n(i)^p$
and $M=\nu_p(C_N(\theta))$. For $x\in\C^N$ and
$1\leqslant j\leqslant N$, the first $j$ coordinates of
$C_N(\theta)x$ depend only on $x_1,\ldots,x_j$. Applying the
operator norm bound to $(x_1,\ldots,x_j,0,\ldots,0)$ gives
\[
  \sum_{i=1}^{j}|(C_N(\theta)x)_i|^p
  \leqslant M^p\sum_{i=1}^{j}|x_i|^p.
\]
The weights are nonincreasing. Multiply the inequality for each
$j<N$ by $w_j-w_{j+1}$ and the inequality for $j=N$ by $w_N$.
After summation, the coefficient of the $i$-th term on each side is
$\sum_{j=i}^{N-1}(w_j-w_{j+1})+w_N=w_i$. Hence
\[
  \sum_{i=1}^{N}a_n(i)^p|(C_N(\theta)x)_i|^p
  \leqslant M^p\sum_{i=1}^{N}a_n(i)^p|x_i|^p.
\]
Now take $v\in\C^N$ and set $x_k=v_k/a_n(k)$.
By the definition of $B_N^{n,n}(\theta)$,
\[
  (B_N^{n,n}(\theta)v)_i=a_n(i)(C_N(\theta)x)_i.
\]
The preceding estimate therefore gives
$\|B_N^{n,n}(\theta)v\|_{\ell^p}\leqslant M\|v\|_{\ell^p}$,
as required.

For $p\in\{0,\infty\}$, $\nu_p$ is the operator norm induced by
the supremum norm, hence the maximum absolute row sum. Since
$a_n(i)\leqslant a_n(k)$ for $k\leqslant i$, we obtain
\[
  \nu_p(B_N^{n,n}(\theta))
  =\max_{1\leqslant i\leqslant N}
    \sum_{k=1}^{i}\frac{a_n(i)}{a_n(k)}|\theta_{i-k+1}|
  \leqslant
    \max_{1\leqslant i\leqslant N}\sum_{k=1}^{i}|\theta_{i-k+1}|
  =\nu_p(C_N(\theta)).
\]
\end{proof}

\begin{proposition}\label{prop:hilbert-symbol}
Let $A$ be a $G_1$-matrix. If $F(z)=\sum_{j\geqslant1}\theta_jz^{j-1}$ is bounded and analytic on
$\D$, then $T_\theta\in\Lc(\lambda_2(A))$ and
\[
\norm{T_\theta x}{2}{n}\leqslant\|F\|_\infty \norm{x}{2}{n},
\quad x\in\lambda_2(A),\ n\in\N.
\]
In particular, if $\|F\|_\infty\leqslant1$, then $\norm{T_\theta^k x}{2}{n}\leqslant\norm{x}{2}{n}$ for all $k\geqslant0$, $x\in\lambda_2(A)$, and $n\in\N$.
\end{proposition}

\begin{proof}
For a polynomial $G$, Parseval's identity on circles of radius $r<1$,
followed by letting $r$ increase to one, bounds the squared $\ell^2$
norm of the coefficients of $FG$ by $\|F\|_\infty^2$ times that of $G$.
Thus $\nu_2(C_N(\theta))\leqslant\|F\|_\infty$.
Lemma~\ref{lem:weighted-finite-sections} and
Theorem~\ref{thm:contG1} give $T_\theta\in\Lc(\lambda_2(A))$ and the asserted norm estimates.
Applying the same argument to $F^k$ yields the bound for $T_\theta^k$.
\end{proof}

\begin{proposition}\label{prop:cancellation-example}
For the matrix $a_n(i)=i^{-1/n}$ there exists a kernel $\theta$ with $R_\Th=1$ such that
\begin{enumerate}[label=\normalfont(\arabic*)]
\item $T_\theta\in\Lc(\lambda_2(A))$ and $\norm{T_\theta^k x}{2}{n}\leqslant\norm{x}{2}{n}$ for all $k\geqslant0$, $x\in\lambda_2(A)$, and $n\in\N$.
\item $T_\theta$ is not continuous on $\lao$ or $\laone$.
\item $T_{|\theta|}$ does not preserve $\lambda_2(A)$.
\end{enumerate}
\end{proposition}

\begin{proof}
Use the Rudin--Shapiro recursion
\[
P_0=Q_0=1,\quad
P_{r+1}=P_r+z^{2^r}Q_r,\quad
Q_{r+1}=P_r-z^{2^r}Q_r.
\]
The polynomials have coefficients in $\{-1,1\}$ and length $2^r$.
On the unit circle,
$|P_r|^2+|Q_r|^2=2^{r+1}$, so
$\|P_r\|_\infty\leqslant\sqrt{2\cdot2^r}$;
see also~\cite{Erdelyi2023}.
Set $N_k=2^{k^2}$ and
\[
F(z)=\sum_{k=1}^{\infty}
\frac{2^{-k}}{\sqrt{2N_k}}z^{N_k}P_{k^2}(z).
\]
The series converges uniformly on the closed unit disk and
$\|F\|_\infty\leqslant\sum_{k\geqslant1}2^{-k}=1$.
Its disjoint coefficient blocks have indices $N_k+1,\dots,2N_k$,
with constant modulus $2^{-k}/\sqrt{2N_k}$ on the $k$-th block.
Proposition~\ref{prop:hilbert-symbol} proves (1).
For the absolute partial sums $s_i$,
\[
a_4(2N_k)s_{2N_k}\geqslant
2^{-3/4}2^{k^2/4-k}\xrightarrow[k]{}\infty.
\]
Proposition~\ref{prop:endpoint-continuity} proves (2).
The block-start coefficient roots tend to one, giving $R_\Th=1$.

For (3), put $x=|\theta|$. Its unweighted squared norm is
$\sum_{k\geqslant1}4^{-k}/2=1/6$, so $x\in\lambda_2(A)$.
In the convolution of the $k$-th block with itself, for every degree
between $5N_k/2$ and $7N_k/2-1$ there are at least $N_k/2$ contributing
pairs. Each resulting coefficient is at least $2^{-2k}/4$.
There are at least $N_k$ such coefficients, all at indices at most $4N_k$.
Consequently, at target index $n=4$,
\[
\norm{T_{|\theta|}x}{2}{4}^2
\geqslant
N_k(4N_k)^{-1/2}(2^{-2k}/4)^2
=\frac1{32}2^{k^2/2-4k}\xrightarrow[k]{}\infty.
\]
Thus $T_{|\theta|}x\notin\lambda_2(A)$.
\end{proof}

\begin{lemma}\label{lem:Theta-analytic}
Let $A$ be a $G_1$-matrix,
let $p\in\{0\}\cup[1,\infty]$, and suppose that
$T_\theta\in\Lc(\lap)$. Then the following statements hold.
\begin{enumerate}[label=\normalfont(\arabic*)]
\item $\theta\in\lap$.
\item If $r_A=1$ (in particular, if $L>0$ and \eqref{eqn:widetildeEL} holds), then $R_\Th\geqslant 1$ and $\Th$ is
analytic on $\D$.
\end{enumerate}
\end{lemma}

\begin{proof}
Since $e_1\in\lap$ and $T_\theta e_1=\theta$, we have $\theta\in\lap$.

For (2), Lemma~\ref{lem:root-parameters}(4) reduces the parenthetical case to $r_A=1$. Fix $0<r<1$. Since $r_A=1$, there exists $n$ such that
$\liminf_{j\to\infty}a_n(j)^{1/j}>r$. The root test then gives
$\sum_{j=1}^\infty r^{j-1}/a_n(j)<\infty$. Since $a_n(j)|\theta_j|\leqslant\norm{\theta}{p}{n}$ for every $j$,
\[
  \sum_{j=1}^\infty |\theta_j|r^{j-1}
  \leqslant
  \norm{\theta}{p}{n}
  \sum_{j=1}^\infty\frac{r^{j-1}}{a_n(j)}
  <\infty.
\]
Thus the power series for $\Th$ converges absolutely and
uniformly on $|z|\leqslant r$. Since $r\in(0,1)$ was arbitrary, $R_\Th\geqslant 1$ and $\Th$ is analytic on $\D$.
\end{proof}

\begin{proposition}\label{prop:compact-nuclear}
Let $A$ be a $G_1$-matrix,
let $p\in\{0\}\cup[1,\infty]$, and let $\theta\in\C^\N$.
If $T_\theta$ is compact on $\lap$, then the following statements hold.
\begin{enumerate}[label=\normalfont(\arabic*)]
\item $\theta_1=0$.
\item If $\theta\neq0$, then $\lap$ is nuclear.
\item The absolute partial sums of $\theta$ belong to $\lap$.
\end{enumerate}
\end{proposition}

\begin{proof}
Choose a common source index $m$ as in
Lemma~\ref{lem:G1cont} and put $u_k=e_k/(2a_m(k))$.
The vectors $T_\theta u_k$ lie in a relatively compact subset
of $\lap$ and converge coordinatewise to zero.
Compactness and metrizability give
$T_\theta u_k\xrightarrow[k]{}0$ in $\lap$.
Their $k$-th weighted coordinate at target $m$ has modulus
$|\theta_1|/2$, proving (1).

If $\theta\neq0$, choose $d\geqslant1$ with
$\theta_{d+1}\neq0$.
For every $n$, the $(k+d)$-th coordinate gives
\[
\frac{a_n(k+d)}{a_m(k)}\xrightarrow[k]{}0.
\]
Taking $n=m$, choose $K\in\N$ such that
$a_m(k+d)\leqslant \tfrac12 a_m(k)$ for every $k\geqslant K$.
Iterating this inequality gives
\[
  \sum_{r=0}^{d-1}a_m(K+jd+r)
  \leqslant 2^{-j}\sum_{r=0}^{d-1}a_m(K+r),
  \quad j\geqslant 0.
\]
Summing over $j$ yields
\[
  \sum_{k=K}^{\infty}a_m(k)
  \leqslant 2\sum_{r=0}^{d-1}a_m(K+r)<\infty.
\]
Now fix $n\in\N$. By boundedness of the ratios, there exist
$C_n>0$ and $K_n\geqslant K$ such that
$a_n(k+d)\leqslant C_n a_m(k)$ for every $k\geqslant K_n$.
Hence
\[
  \sum_{k=K_n+d}^{\infty}a_n(k)
  =\sum_{k=K_n}^{\infty}a_n(k+d)
  \leqslant C_n\sum_{k=K_n}^{\infty}a_m(k)<\infty.
\]
Thus every row is summable, and
Lemma~\ref{lem:nuclear-criteria} gives~\textup{(2)}.

For (3), the zero kernel is immediate.
Otherwise, (2) and Corollary~\ref{cor:nuclear-orders} give
$\lap=\laone=\lao$ topologically.
Since $T_\theta e_1=\theta\in\lap$, we have $\theta\in\laone$.
Lemma~\ref{lem:partial-sums} shows that its absolute partial
sums belong to $\lao=\lap$.
\end{proof}

\begin{theorem}\label{thm:compG1}
For $\theta\in\C^\N$ and the $G_1$-space $\lap$, the following statements are equivalent.
\begin{enumerate}[label=\normalfont(\arabic*)]
\item $T_\theta$ is compact on $\lap$.
\item There exists $m \in \N$ such that for every $n \in \N$,
\begin{equation}\label{eq:comp}
b_i(n,m)\xrightarrow[i]{}0.
\end{equation}
\item There exists $m \in \N$ such that for every $n \in \N$,
$\sup_i b_i(n,m)<\infty$.
\end{enumerate}
Compactness at one order is equivalent to compactness at every order.
\end{theorem}

\begin{proof}
First let $p=0$. For $(1)\Rightarrow(2)$, choose the common index
$m$ given by Lemma~\ref{lem:G1cont}(2) and let
$\widetilde T_\theta$ be the corresponding compact extension.
For each $i$, set
\[
  x_k^{(i)}=
  \begin{cases}
    \varepsilon_{i-k+1}/a_m(k), & k\leqslant i,\\
    0, & k>i,
  \end{cases}
  \quad
  \varepsilon_j=
  \begin{cases}
    \overline{\theta_j}/|\theta_j|, & \theta_j\neq0,\\
    0, & \theta_j=0.
  \end{cases}
\]
Then $\norm{x^{(i)}}{0}{m}\leqslant1$ and
$
  a_n(i)\bigl|(\widetilde T_\theta x^{(i)})_i\bigr|
  =b_i(n,m).
$
By Lemma~\ref{lem:c0an-criterion}, the left-hand side tends to zero
for every $n$, giving~\eqref{eq:comp}.

The implication $(2)\Rightarrow(3)$ is immediate. For
$(3)\Rightarrow(1)$, Proposition~\ref{prop:endpoint-continuity}
gives continuity on $\lao$. With the index $m$ in $(3)$, for
each $n$ there is $C_n>0$ such that
\[
  \norm{T_\theta x}{0}{n}\leqslant C_n\norm{x}{0}{m},
  \quad x\in\lao.
\]
Lemma~\ref{lem:G1cont}(3) now gives compactness.

The case $\theta=0$ is immediate. If $\theta\neq0$ and $T_\theta$
is compact at any order, Proposition~\ref{prop:compact-nuclear}
gives nuclearity, and Corollary~\ref{cor:nuclear-orders} identifies
all orders topologically. Thus compactness at any order implies
compactness at order zero, hence $(2)$ and $(3)$. Conversely,
either $(2)$ or $(3)$ gives compactness at order zero, and the same
two results extend it to every order.
\end{proof}

\begin{corollary}\label{cor:l1compact}
Let $A$ be a $G_1$-matrix,
and let $p\in\{0\}\cup[1,\infty]$.
For $\theta\in\ell^1$, the following statements hold.
\begin{enumerate}[label=\normalfont(\arabic*)]
\item $T_\theta\in\Lc(\lap)$ and
\[
\norm{T_\theta x}{p}{n}\leqslant\|\theta\|_1\norm{x}{p}{n},
\quad n\in\N,\ x\in\lap.
\]
\item If $S$ is compact, then $T_\theta$ is compact
if and only if $\theta_1=0$.
\end{enumerate}
\end{corollary}

\begin{proof}
(1) Fix $n$ and $x\in\lap$, and put $v_i=a_n(i)|x_i|$.
By monotonicity,
\[
a_n(i)|(T_\theta x)_i| \leqslant
\sum_{j=1}^{i}|\theta_j|a_n(i)|x_{i-j+1}| \leqslant
\sum_{j=1}^{i}|\theta_j|a_n(i-j+1)|x_{i-j+1}|
=(|\theta|*v)_i.
\]
For $1\leqslant p<\infty$, Young's inequality gives
$
\norm{T_\theta x}{p}{n}
\leqslant\||\theta|*v\|_p
\leqslant\|\theta\|_1\|v\|_p
=\|\theta\|_1\norm{x}{p}{n}.
$
At orders zero and infinity, the same estimate holds
with the supremum norm.
Since $\lambda_\infty(A)=\lao$, these estimates give
$T_\theta x\in\lap$ and continuity at every order.

(2) If $T_\theta$ is compact, then $\theta_1=0$
by Proposition~\ref{prop:compact-nuclear}.
Conversely, suppose that $S$ is compact and $\theta_1=0$.
Put
$
\eta_j=\theta_{j+1},
\, j\in\N.
$
Then $\eta\in\ell^1$, so (1) gives $T_\eta\in\Lc(\lap)$.
Since
$
T_\theta=ST_\eta,
$
the operator $T_\theta$ is compact.
\end{proof}

\begin{remark}\label{rem:compact-quantifiers}
The common source index in Theorem~\ref{thm:compG1} is essential.
For $a_n(i)=i^{-1/n}$ and $\theta=e_1$, the absolute partial
sums belong to $\lao$, and the identity is continuous at every
order.
It is compact at none of them, since $\theta_1=1$ contradicts
Proposition~\ref{prop:compact-nuclear}(1).
\end{remark}

\begin{proposition}\label{prop:L0compact}
For $p \in \{0\} \cup [1,\infty]$, let $\lap$ be a nuclear $G_1$-space. Then, the following statements are equivalent.
\begin{enumerate}[label=\normalfont(\arabic*)]
\item $T_\theta\in\Lc(\lap)$.
\item $\theta\in \lap$.
\end{enumerate}
In particular, the equivalence holds when $R_A=0$, hence also when $L=0$.
\end{proposition}

\begin{proof}
If $T_\theta\in\Lc(\lap)$, then $\theta=T_\theta e_1\in\lap$.
Conversely, suppose that $\theta\in\lap$. Since $\lap$ is nuclear,
Corollary~\ref{cor:nuclear-orders} gives $\theta\in\laone$.
Lemma~\ref{lem:weighted-young} then gives $T_\theta\in\Lc(\lap)$.

By Lemma~\ref{lem:root-parameters}, $L=0$ implies $R_A=0$,
and $R_A=0$ implies that $\lap$ is nuclear.
\end{proof}

\begin{remark}\label{rem:L0-compact-examples}
For $a_n(i)=\exp(-i^2/n)$ the shift is continuous but not compact.
For any source $m$, its nonzero row term at target $2m$ is
\[
\frac{a_{2m}(i)}{a_m(i-1)}
=\exp\!\left(\frac{i^2}{2m}-\frac{2i}{m}+\frac1m\right),\quad i\geqslant2,
\]
which is unbounded. For $a_n(i)=\exp(-i!/n)$ the shift is compact:
the common source $m=1$ gives
\[
\frac{a_n(i)}{a_1(i-1)}
=\exp\!\left((i-1)!\left(1-\frac{i}{n}\right)\right)
\xrightarrow[i]{}0.
\]
Both matrices have $L=0$ and satisfy $a_n=a_{2n}^2$.
\end{remark}

\begin{proposition}\label{prop:invertG1}
The map $T_\theta$ is invertible on $\C^\N$ if and only if $\theta_1\neq0$; its inverse is $T_\varphi$, where
\[
\varphi_1=\theta_1^{-1},\quad
\varphi_n=-\theta_1^{-1}\sum_{k=1}^{n-1}\theta_{n-k+1}\varphi_k
\quad(n\geqslant2),
\]
and the formal symbols satisfy $\Th\Phi=1$, with $\Phi=1/\Th$ wherever both series converge.

Moreover, for a $G_1$-matrix $A$, $p\in\{0\}\cup[1,\infty]$, and $T_\theta\in\Lc(\lap)$, $T_\theta$ is a topological isomorphism of $\lap$ onto itself if and only if $\theta_1\neq0$ and $T_\varphi\in\Lc(\lap)$.
\end{proposition}

\begin{proof}
On $\C^\N$, if $\theta_1=0$, the range has first coordinate zero.
Otherwise the recurrence solves $\theta*\varphi=e_1$.
Commutativity gives $\varphi*\theta=e_1$ and hence the two-sided
coordinatewise inverse $T_\varphi$. Comparing coefficients gives $\Th\Phi=1$
as formal series. Absolute convergence gives the identity inside the
common disk of convergence, and at a boundary point where both series
converge, Abel's theorem gives the same identity by radial limits.

Now suppose that $T_\theta\in\Lc(\lap)$ is a topological isomorphism of
$\lap$ onto itself. Since $e_1\in\lap$, we have $\theta_1\neq0$.
For each $y\in\lap$, the equation $T_\theta x=y$ has the unique coordinatewise solution
$x=T_\varphi y$. Since $T_\theta^{-1}y$ is a solution in $\lap$,
$T_\varphi y=T_\theta^{-1}y$, so $T_\varphi\in\Lc(\lap)$.
Conversely, if $\theta_1\neq0$ and $T_\varphi\in\Lc(\lap)$, the coordinatewise identities
$T_\theta T_\varphi=I$ and $T_\varphi T_\theta=I$ restrict to $\lap$, making $T_\theta$ an isomorphism with inverse $T_\varphi$.
\end{proof}

\section{Spectral Properties}\label{sec:spec}

\subsection{Ordinary and Waelbroeck spectra}\label{subsec:spec-main}

For a locally convex Hausdorff space $X$ and $T\in\Lc(X)$,
the \emph{resolvent set} $\rho(T;X)$ of $T$ consists of all
$\lambda\in\C$ such that $(\lambda I-T)^{-1}$ exists in $\Lc(X)$.
The set
$\sigma(T;X):=\C\setminus\rho(T;X)$
is called the \emph{spectrum} of $T$ on $X$.
The \emph{point spectrum} $\sigma_{pt}(T;X)$ consists of all
$\lambda\in\C$ such that $\lambda I-T$ is not injective.
The \emph{residual spectrum} $\sigma_r(T;X)$ consists of all
$\lambda\in\C$ such that $\lambda I-T$ is injective and has
non-dense range.
The \emph{continuous spectrum} $\sigma_c(T;X)$ consists of all
$\lambda\in\C$ such that $\lambda I-T$ is injective and has
dense proper range.
If $X$ is a Fr\'echet space, the open mapping theorem implies
$
\lambda\in\rho(T;X)
$ if and only if
$
\lambda I-T\text{ is bijective}.
$
In this case, the point, residual, and continuous spectra
are pairwise disjoint and their union is $\sigma(T;X)$.

The \emph{Waelbroeck resolvent set} $\rho^*(T;X)$ consists of all
$\lambda\in\rho(T;X)$ for which there exists a neighbourhood
$V$ of $\lambda$, contained in $\rho(T;X)$, such that
$
\{(\mu I-T)^{-1}:\mu\in V\}
$
is equicontinuous.
The set
$\sigma^*(T;X):=\C\setminus\rho^*(T;X)$
is called the \emph{Waelbroeck spectrum} of $T$ on $X$.
Then $\sigma^*(T;X)$ is closed and
$
\overline{\sigma(T;X)}\subseteq\sigma^*(T;X).
$
The ordinary spectrum need not be closed; see~\cite{Jorda2023}.

\begin{proposition}\label{prop:emptypt}
Let $A$ be a $G_1$-matrix,
let $p\in\{0\}\cup[1,\infty]$, and let
$T_\theta\in\Lc(\lap)$.
Then the following statements hold.
\begin{enumerate}[label=\normalfont(\arabic*)]
\item If $\theta=\theta_1e_1$, then
$\sigma_{pt}(T_\theta;\lap)=\{\theta_1\}$.
\item If $\theta\neq\theta_1e_1$, then
$\sigma_{pt}(T_\theta;\lap)=\varnothing$.
\item $\theta_1\in\sigma(T_\theta;\lap)$.
\end{enumerate}
\end{proposition}

\begin{proof}
The scalar case is immediate.
Suppose that $\theta\neq\theta_1e_1$ and put
$r=\min\{j\geqslant2:\theta_j\neq0\}$.
If $T_\theta x=\lambda x$ with $\lambda\neq\theta_1$,
the triangular equations give $x_i=0$ successively.
If $\lambda=\theta_1$, the $r$-th equation gives
$\theta_rx_1=0$.
Once $x_1,\dots,x_{k-1}$ vanish, the $(r+k-1)$-th equation
gives $\theta_rx_k=0$.
Thus $x=0$, proving (2).
Finally,
$
(\theta_1I-T_\theta)(\lap)
\subseteq\{x\in\lap:x_1=0\}.
$
Since $e_1\in\lap$, the operator $\theta_1I-T_\theta$
is not surjective, proving (3).
\end{proof}

We identify continuous functionals with their coefficient sequences under
the bilinear pairing $\langle x,y\rangle=\sum_i x_iy_i$.
For finite $p$, let $q$ be its conjugate exponent, including $q=\infty$
when $p=1$. For $p=0,\infty$, put $q=1$.
The canonical completions and their Banach duals give, as coefficient sets,
\[
(\lap)'=\bigcup_n\ell^q(1/a_n),\quad
\ell^q(1/a_n)=\{y:(y_i/a_n(i))_i\in\ell^q\};
\]
see~\cite[Section~27]{MeiseVogt1997}.
At order infinity the completion used here is $c_0(a_n)$.

\begin{lemma}\label{lem:geom-dual}
Let $A$ be a $G_1$-matrix,
and let $p\in\{0\}\cup[1,\infty]$.
For $z\in\C$, put $y^z=(z^{i-1})_i$, with $y^0=e_1$.
The following statements are equivalent.
\begin{enumerate}[label=\normalfont(\arabic*)]
\item $y^z$ defines a continuous linear functional on $\lap$
under the bilinear pairing.
\item There exists $n$ such that
\[
\sum_{i=1}^{\infty}\frac{|z|^{i-1}}{a_n(i)}<\infty.
\]
\end{enumerate}
The set of such $z$ is independent of $p$ and equals
\[
\Omega_A=
\begin{cases}
\{0\},&r_A=0,\\
\D,&r_A=1.
\end{cases}
\]
\end{lemma}

\begin{proof}
Note that for every $p\in\{0\}\cup[1,\infty]$ we have $a_n(i)|x_i|\leqslant \norm{x}{p}{n}$ and $\norm{e_i}{p}{n}=a_n(i)$.

(2)$\Rightarrow$(1).
For $x\in\lap$,
\[
\sum_{i=1}^{\infty}|x_i z^{i-1}|
\leqslant
\norm{x}{p}{n}
\sum_{i=1}^{\infty}\frac{|z|^{i-1}}{a_n(i)}
<\infty.
\]
Thus the pairing defines a continuous linear functional.

(1)$\Rightarrow$(2).
Let $f_z$ be the continuous functional with coefficients $y^z$.
There exist $n$ and $C>0$ such that
\[
|f_z(x)|\leqslant C \norm{x}{p}{n},
\quad x\in\lap.
\]
Taking $x=e_i$ gives
$
|z|^{i-1}\leqslant C a_n(i),
\, i\in\N.
$
The case $z=0$ is immediate. Suppose that $z\neq0$.
Since $a_n(i)\to0$, the preceding inequality implies $|z|<1$.

Choose $m>n$ and $D>0$ such that $a_n\leqslant D a_m^2$.
Then
\[
\frac{|z|^{i-1}}{a_m(i)}
\leqslant
\sqrt D\,
\frac{|z|^{i-1}}{\sqrt{a_n(i)}}
=
\sqrt D\,|z|^{(i-1)/2}
\sqrt{\frac{|z|^{i-1}}{a_n(i)}}
\leqslant
\sqrt{DC}\,|z|^{(i-1)/2}.
\]
Consequently,
\[
\sum_{i=1}^{\infty}\frac{|z|^{i-1}}{a_m(i)}
\leqslant
\frac{\sqrt{DC}}{1-\sqrt{|z|}}
<\infty.
\]

It remains to determine $\Omega_A$.
Clearly, $0\in\Omega_A$ and $\Omega_A\subseteq\D$.
If $z\in\Omega_A\setminus\{0\}$, the coefficient bound gives
$
a_n(i)^{1/i}
\geqslant C^{-1/i}|z|^{(i-1)/i},
$
and hence
$
r_A\geqslant
\liminf_{i\to\infty}a_n(i)^{1/i}
\geqslant |z|>0.
$
Lemma~\ref{lem:root-parameters} therefore gives $r_A=1$.

Conversely, suppose that $r_A=1$ and $0<|z|<1$.
Choose $n$ such that
$
\liminf_{i\to\infty}a_n(i)^{1/i}>|z|.
$
Then
\[
\limsup_{i\to\infty}
\left(\frac{|z|^{i-1}}{a_n(i)}\right)^{1/i}
=
\frac{|z|}
{\liminf_{i\to\infty}a_n(i)^{1/i}}
<1.
\]
The root test gives (2), so $z\in\Omega_A$.
This proves the stated formula.
\end{proof}

\begin{lemma}\label{lem:geom}
If $\sum_j|\theta_j||z|^{j-1}<\infty$, the formal transpose satisfies
\[
(T_\theta^ty^z)_i
=\sum_{j=1}^{\infty}\theta_jz^{i+j-2}
=\Th(z)z^{i-1}.
\]
If $T_\theta\in\Lc(\lap)$ and $y^z\in (\lap)'$, this is the genuine dual identity
$T_\theta^ty^z=\Th(z)y^z$; in particular, $\Th(\Omega_A)\subseteq\sigma_{pt}(T_\theta^t;(\lap)')$.
\end{lemma}

\begin{proof}
Absolute convergence proves the coordinate formula.
Under the assumptions of the dual identity, $\theta=T_\theta e_1$ belongs
to $\lap$. Lemma~\ref{lem:geom-dual} gives an index $n$ with
$\sum_j |z|^{j-1}/a_n(j)<\infty$. Thus
\[
\sum_j|\theta_j||z|^{j-1}
\leqslant \norm{\theta}{p}{n}\sum_j\frac{|z|^{j-1}}{a_n(j)}<\infty.
\]
Evaluation on each $e_i$ gives the dual identity on $c_{00}$.
Continuity and density extend it to $\lap$, and $\langle e_1,y^z\rangle=1$ shows that $y^z\neq 0$.
\end{proof}

\begin{lemma}\label{lem:L-row}
For each $n$ and $s>L$ there exists $C>0$ such that
\begin{equation}\label{eq:L-row}
\frac{a_n(i)}{a_n(i-j+1)}\leqslant C s^{j-1}
\quad(1\leqslant j\leqslant i).
\end{equation}
\end{lemma}

\begin{proof}
Put $q_\ell=a_n(\ell+1)/a_n(\ell)$ and choose $N$ with
$q_\ell\leqslant s$ for $\ell\geqslant N$.
Set $C=\prod_{\ell=1}^{N-1}\max\{1,q_\ell/s\}$.
For $k=i-j+1$,
\[
\frac{a_n(i)}{a_n(k)}
=s^{i-k}\prod_{\ell=k}^{i-1}\frac{q_\ell}{s}
\leqslant C s^{j-1}.
\]
The empty product is one, and the constant includes every exceptional
initial ratio.
\end{proof}

\begin{lemma}\label{lem:analytic-kernel}
Let $A$ be a $G_1$-matrix, and let
$p\in\{0\}\cup[1,\infty]$. Suppose that the power series
$H(z)=\sum_{j\geqslant1}\chi_jz^{j-1}$ has radius of convergence
$R_H>R_A$. Then the following statements hold.
\begin{enumerate}[label=\normalfont(\arabic*)]
\item $\chi\in\laone$ and $T_\chi\in\Lc(\lap)$.
\item The series $\sum_{j\geqslant1}\chi_jS^{j-1}$ converges to
$T_\chi$ in $\Lc_b(\lap)$.
\item If $R_H>L$, then for every $n$ there exists $C_n>0$ such that
$\norm{T_\chi x}{p}{n}\leqslant C_n\norm{x}{p}{n}$ for every
$x\in\lap$.
\end{enumerate}
\end{lemma}

\begin{proof}
Choose $R_A<t<r<R_H$ and put $M_r=\max_{|z|=r}|H(z)|$.
Cauchy's estimates give $|\chi_j|\leqslant M_r r^{-(j-1)}$.
For each $n$, since $\limsup_{j\to\infty}a_n(j)^{1/j}<t$,
there exists $K_n(t)>0$ such that
$a_n(j)\leqslant K_n(t)t^{j-1}$ for every $j$. Thus
\[
  \norm{\chi}{1}{n}
  \leqslant \frac{M_r K_n(t)}{1-t/r}.
\]
In particular, for fixed $t$ and $r$, this bound is uniform over
families of symbols with a common bound on $|z|=r$.
Lemma~\ref{lem:weighted-young} now gives (1) and (2).

For (3), choose $L<s<r<R_H$ and set $M_r=\max_{|z|=r}|H(z)|$
for this choice of $r$. By~\eqref{eq:L-row}, for each $n$ there
exists $C_n(s)>0$ such that
\[
  \norm{S^{j-1}x}{p}{n}
  \leqslant C_n(s)s^{j-1}\norm{x}{p}{n}
  \qquad (j\geqslant 1,\ x\in\lap).
\]
Applying the triangle inequality to the partial sums in (2) and
passing to the limit gives
\[
  \norm{T_\chi x}{p}{n}
  \leqslant
  \frac{M_r C_n(s)}{1-s/r}\norm{x}{p}{n}.
\]
\end{proof}

Note that Lemma~\ref{lem:analytic-kernel}(3) yields index-preserving seminorm estimates (cf.~\cite{D2024} for tameness of Toeplitz operators on power series spaces).

\begin{proposition}\label{prop:outerG1}
Let $A$ be a $G_1$-matrix, and let
$p\in\{0\}\cup[1,\infty]$. Suppose that the power series
$\Th(z)=\sum_{j\geqslant1}\theta_jz^{j-1}$ has radius of
convergence $R_\Th>R_A$. Then the following statements hold.
\begin{enumerate}[label=\normalfont(\arabic*)]
\item $T_\theta\in\Lc(\lap)$.
\item $\sigma^*(T_\theta;\lap)\subseteq\Th(\overline D_{R_A})$.
\end{enumerate}
\end{proposition}

\begin{proof}
Assertion (1) follows from Lemma~\ref{lem:analytic-kernel}(1). For (2), let $\lambda_0\notin\Th(\overline D_{R_A})$. The
continuous function $z\mapsto|\lambda_0-\Th(z)|$ has a positive
minimum on $\overline D_{R_A}$. Let $d$ be half this minimum.
By continuity and compactness, there exists
$R_A<r_0<R_\Th$ such that
$
  |\lambda_0-\Th(z)|\geqslant d,
  \, |z|\leqslant r_0.
$
Indeed, otherwise there would be points $z_k$ with
$|z_k|\leqslant R_A+1/k$ and $|\lambda_0-\Th(z_k)|<d$ for
all sufficiently large $k$. A limit point would lie in
$\overline D_{R_A}$ and contradict the definition of $d$.

For $|\mu-\lambda_0|<d/2$, we therefore have
$|\mu-\Th(z)|>d/2$ for $|z|\leqslant r_0$. Thus
\[
  F_\mu(z)=\frac{1}{\mu-\Th(z)}
  =\sum_{j\geqslant1}\varphi_j^\mu z^{j-1}
\]
is analytic on $D_{r_0}$ and bounded there by $2/d$.
Fix $R_A<r<r_0$. Cauchy's estimates give
$|\varphi_j^\mu|\leqslant (2/d)r^{-(j-1)}$ for all $j$, uniformly
in $\mu$. By the uniform estimate in the proof of
Lemma~\ref{lem:analytic-kernel}, the kernels $\varphi^\mu$ form a
bounded subset of $\laone$. Lemma~\ref{lem:weighted-young} then
gives, for each $n$, an index $m$ and a constant $C_n>0$,
independent of $\mu$, such that
\[
  \norm{T_{\varphi^\mu}x}{p}{n}
  \leqslant C_n\norm{x}{p}{m},
  \quad x\in\lap.
\]

The coefficient identity $(\mu-\Th)F_\mu=1$ yields the
two-sided inverse identity on $\lap$,
\[
  (\mu I-T_\theta)^{-1}=T_{\varphi^\mu}.
\]
Hence the disk $|\mu-\lambda_0|<d/2$ lies in
$\rho(T_\theta;\lap)$, and the preceding norm estimates show
that the resolvents on this disk are equicontinuous. Therefore
$\lambda_0\in\rho^*(T_\theta;\lap)$.
\end{proof}

\begin{proposition}\label{prop:shift-resolvent}
Let $A$ be a $G_1$-matrix,
and let $p\in\{0\}\cup[1,\infty]$.
For $\zeta\in\C\setminus\{0\}$, put
\[
A_\zeta=I-\zeta^{-1}S\in\Lc(\lap).
\]
Then the following statements hold.
\begin{enumerate}[label=\normalfont(\arabic*)]
\item $A_\zeta$ is injective.
\item If $|\zeta|>1$, then $A_\zeta$ is an isomorphism.
\item If $|\zeta|=1$, then $A_\zeta(\lap)$ is dense in $\lap$, and $A_\zeta$ is an isomorphism if and only if $\lap$ is nuclear.
\item If $0<|\zeta|<1$, then $A_\zeta$ is an isomorphism if and only if $R_A=0$, and $A_\zeta(\lap)$ is dense in $\lap$ if and only if $r_A=0$.
\end{enumerate}
\end{proposition}

\begin{proof}
The operator $A_\zeta$ is formally invertible on $\C^\N$,
with inverse kernel
$
\psi_j=\zeta^{-(j-1)},
\, j\in\N.
$
In particular, $A_\zeta$ is injective, proving (1).

(2) If $|\zeta|>1$, then
\[
\sum_{j=1}^{\infty}|\psi_j|
=\sum_{j=1}^{\infty}|\zeta|^{-(j-1)}
=\frac{1}{1-|\zeta|^{-1}}<\infty.
\]
Corollary~\ref{cor:l1compact}(1) gives
$T_\psi\in\Lc(\lap)$, and the formal inverse identities show that
$A_\zeta T_\psi=T_\psi A_\zeta=I$.

(3) Suppose that $|\zeta|=1$. For each $k\in\N$,
\[
A_\zeta\left(\sum_{j=0}^{N-1}\zeta^{-j}e_{k+j}\right)
=e_k-\zeta^{-N}e_{k+N}.
\]
For every $n$, the error has seminorm
$a_n(k+N)\xrightarrow[N]{}0$.
Thus every $e_k$ belongs to the closure of $A_\zeta(\lap)$,
and density of $c_{00}$ proves density of $A_\zeta(\lap)$.

Here $|\psi_j|=1$ for all $j$. If $\lap$ is nuclear, every row is summable by
Lemma~\ref{lem:nuclear-criteria}, hence $\psi\in\laone$, and
Lemma~\ref{lem:weighted-young} gives a continuous inverse.
Conversely, suppose that $A_\zeta$ is an isomorphism; its inverse agrees with $T_\psi$.
At finite order, $\psi=A_\zeta^{-1}e_1\in\lap$ and
$|\psi_j|=1$ imply $\boldsymbol1\in\lap$, so Corollary~\ref{cor:nuclear-orders}(4) gives nuclearity.
At orders zero and infinity, Proposition~\ref{prop:endpoint-continuity} gives
$\psi\in\laone$; since $|\psi_j|=1$, every row is summable, and
Lemma~\ref{lem:nuclear-criteria} again gives nuclearity.

(4) Suppose that $0<|\zeta|<1$.
If $R_A=0$, then, for every $n$,
\[
\limsup_{j\to\infty}
\left(a_n(j)|\psi_j|\right)^{1/j}
=
\frac{1}{|\zeta|}
\limsup_{j\to\infty}a_n(j)^{1/j}
=0.
\]
The root test gives $\psi\in\laone$, Lemma~\ref{lem:weighted-young} gives
$T_\psi\in\Lc(\lap)$, and $A_\zeta T_\psi=T_\psi A_\zeta=I$.
If $R_A=1$, choose $n$ such that
$\limsup_{j\to\infty}a_n(j)^{1/j}>|\zeta|$.
Then $\limsup_{j\to\infty}\left(a_n(j)|\psi_j|\right)^{1/j}>1$,
so $(a_n(j)|\psi_j|)_j$ is unbounded and $\psi\notin\lap$ at every order.
Since $\psi$ is the unique formal solution of $A_\zeta x=e_1$, $A_\zeta$ is not surjective.
Lemma~\ref{lem:root-parameters}(1) gives the first equivalence in (4).

For the density assertion in (4), if $r_A=1$, Lemma~\ref{lem:geom-dual} gives a nonzero
continuous functional
\[
f_\zeta(x)=\sum_{i=1}^{\infty}x_i\zeta^{i-1}.
\]
Since $f_\zeta(Sx)=\zeta f_\zeta(x)$, we have
$f_\zeta(A_\zeta x)=f_\zeta(x)-\zeta^{-1}f_\zeta(Sx)=0$,
so $A_\zeta(\lap)\subseteq\ker f_\zeta\neq\lap$ and the range is not dense.

If $r_A=0$, fix $k\in\N$. For every $m$,
$\liminf_{i\to\infty}a_m(i)^{1/i}=0$, and therefore
\[
\liminf_{N\to\infty}
\left(|\zeta|^{-N}a_m(k+N)\right)^{1/N}=0.
\]
Choose integers $N_m>N_{m-1}$, with $N_0=0$, such that
$|\zeta|^{-N_m}a_m(k+N_m)<1/m$, and put
\[
v_m=\sum_{j=0}^{N_m-1}\zeta^{-j}e_{k+j}\in c_{00}.
\]
Then $A_\zeta v_m=e_k-\zeta^{-N_m}e_{k+N_m}$.
For every fixed $n$ and $m\geqslant n$,
\[
\norm{A_\zeta v_m-e_k}{p}{n}
=|\zeta|^{-N_m}a_n(k+N_m)
\leqslant|\zeta|^{-N_m}a_m(k+N_m)
<\frac{1}{m}.
\]
Thus $e_k\in\overline{A_\zeta(\lap)}$ for every $k$.
Density of $c_{00}$ (Lemma~\ref{lem:order-spaces}) gives $\overline{A_\zeta(\lap)}=\lap$,
and Lemma~\ref{lem:root-parameters}(1) completes the proof.
\end{proof}

\begin{lemma}\label{lem:boundary-symbol}
Let $A$ be a $G_1$-matrix,
and let $p\in\{0\}\cup[1,\infty]$.
Assume that $R_\Th>1$ and
$
\lambda\in\Th(\overline\D)\setminus\Th(\D).
$
Then the following statements hold.
\begin{enumerate}[label=\normalfont(\arabic*)]
\item $\lambda I-T_\theta$ is injective.
\item $\operatorname{Im}(\lambda I-T_\theta)$ is dense in $\lap$.
\item $\lambda I-T_\theta$ is an isomorphism if and only if
$\lap$ is nuclear.
\end{enumerate}
\end{lemma}

\begin{proof}
The hypothesis on $\lambda$ implies that $\Th$ is nonconstant.
The zeros of $\lambda-\Th$ in $\overline\D$ form a nonempty
finite set
$
\zeta_1,\dots,\zeta_q\in\partial\D,
$
with respective multiplicities $d_1,\dots,d_q$.
Choose $1<r<R_\Th$ such that these are the only zeros
in $D_r$. Then
\[
\lambda-\Th(z)
=h(z)\prod_{\nu=1}^{q}(1-z/\zeta_\nu)^{d_\nu},
\]
where $h$ and $1/h$ are analytic on $D_r$.
Let $H$ and $K$ be the Cauchy product operators associated with
the Taylor coefficients of $h$ and $1/h$, respectively.
Since $R_A\leqslant1<r$,
Lemma~\ref{lem:analytic-kernel} gives
$
H,K\in\Lc(\lap),
\, HK=KH=I.
$
The coefficient identities yield
\[
U:=\lambda I-T_\theta
=H\prod_{\nu=1}^{q}A_{\zeta_\nu}^{d_\nu}.
\]
By Proposition~\ref{prop:shift-resolvent}(1) and~(3), each $A_{\zeta_\nu}$
is injective and has dense range.
Since $H$ is an isomorphism, $U$ is injective.
Moreover, for continuous dense-range operators $B$ and $C$,
$
B(\lap)
=B\bigl(\overline{C(\lap)}\bigr)
\subseteq\overline{BC(\lap)},
$
so $\overline{BC(\lap)}=\lap$.
Applying this successively to the factors of $U$ gives
$
\overline{U(\lap)}=\lap.
$
This proves (1) and (2).
If $\lap$ is nuclear, Proposition~\ref{prop:shift-resolvent}(3)
makes every $A_{\zeta_\nu}$ an isomorphism, so $U$ is an isomorphism.
Conversely, suppose that $U$ is an isomorphism.
Put
\[
B=A_{\zeta_1},
\quad
C=H A_{\zeta_1}^{d_1-1}
\prod_{\nu=2}^{q}A_{\zeta_\nu}^{d_\nu}.
\]
Then $U=BC=CB$, and therefore $B$ commutes with $U^{-1}$.
Consequently, $B(CU^{-1})=I$ and $(CU^{-1})B=CBU^{-1}=I$.
Thus $B=A_{\zeta_1}$ is an isomorphism.
Proposition~\ref{prop:shift-resolvent}(3) implies that $\lap$ is nuclear,
proving (3).
\end{proof}

\begin{theorem}\label{thm:specG1}
Let $A$ be a $G_1$-matrix, and let $p\in\{0\}\cup[1,\infty]$.
Assume $R_\Th>R_A$.
Then the following statements hold.
\begin{enumerate}[label=\normalfont(\arabic*)]
\item $T_\theta\in\Lc(\lap)$.
\item $\sigma^*(T_\theta;\lap)=\Th(\overline D_{R_A})$.
\item
\[
\sigma(T_\theta;\lap)=\begin{cases}
\{\theta_1\},&R_A=0,\\
\Th(\D),&R_A=1,\ \lap \text{ nuclear},\\
\Th(\overline\D),&R_A=1,\ \lap\text{ non-nuclear}.
\end{cases}
\]
\end{enumerate}
\end{theorem}

\begin{proof}
Proposition~\ref{prop:outerG1} gives $T_\theta\in\Lc(\lap)$ and $\sigma(T_\theta;\lap)\subseteq\sigma^*(T_\theta;\lap)\subseteq\Th(\overline D_{R_A})$, proving (1).
If $R_A=0$ (and hence whenever $L=0$), $\Th(\overline D_0)=\{\theta_1\}$, while $\theta_1\in\sigma(T_\theta;\lap)$ by Proposition~\ref{prop:emptypt}(3); thus $\sigma(T_\theta;\lap)=\sigma^*(T_\theta;\lap)=\{\theta_1\}$.
If $\Th\equiv\theta_1$, then $T_\theta=\theta_1I$ and $(\lambda I-T_\theta)^{-1}=(\lambda-\theta_1)^{-1}I$ for $\lambda\neq\theta_1$, giving the same singleton spectra.
We may therefore assume that $R_A=1$ and $\Th$ is nonconstant; in particular, $R_\Th>1$.

Fix $\lambda\in\Th(\D)$ and choose $\zeta\in\D$ such that
$\Th(\zeta)=\lambda$. If $d\geqslant1$ is the multiplicity of
this zero, then
\[
\lambda-\Th(z)=(z-\zeta)^d h(z),
\]
where $h$ is analytic on $D_{R_\Th}$ and $h(\zeta)\neq0$.
Let $H$ be the Cauchy product operator associated with the
Taylor coefficients of $h$.
Lemma~\ref{lem:analytic-kernel} gives $H\in\Lc(\lap)$, and
the coefficient identities yield
$
U:=\lambda I-T_\theta=B_\zeta^dH=HB_\zeta^d, \,  B_\zeta:=S-\zeta I.
$

Suppose that $U$ is invertible. Since $B_\zeta U=UB_\zeta$,
we also have $B_\zeta U^{-1}=U^{-1}B_\zeta$.
Consequently,
$
Q:=B_\zeta^{d-1}HU^{-1}\in\Lc(\lap)
$
satisfies
$
B_\zeta Q =B_\zeta^dHU^{-1}=I, \,
QB_\zeta =B_\zeta^dHU^{-1}=I.
$
Thus $B_\zeta$ is invertible.
If $\zeta=0$, this contradicts
$
S(\lap)\subseteq\{x\in \lap:x_1=0\}.
$
If $\zeta\neq0$, then
$
B_\zeta=-\zeta A_\zeta,
\, 0<|\zeta|<1,
$
contradicting Proposition~\ref{prop:shift-resolvent}(4).
Therefore
$
\Th(\D)\subseteq\sigma(T_\theta;\lap).
$

Since $\Th$ is continuous on $\overline\D$,
$
\overline{\Th(\D)}=\Th(\overline\D).
$
Closedness of $\sigma^*(T_\theta;\lap)$ now gives
\[
\Th(\overline\D)
=\overline{\Th(\D)}
\subseteq
\overline{\sigma(T_\theta;\lap)}
\subseteq
\sigma^*(T_\theta;\lap).
\]
Together with Proposition~\ref{prop:outerG1}, this proves
$
\sigma^*(T_\theta;\lap)=\Th(\overline\D).
$
Moreover,
$
\Th(\D)
\subseteq\sigma(T_\theta;\lap)
\subseteq\Th(\overline\D).
$
For
$\lambda\in\Th(\overline\D)\setminus\Th(\D)$,
Lemma~\ref{lem:boundary-symbol} gives
$\lambda\in\rho(T_\theta;\lap)$ if and only if
$\lap$ is nuclear. Hence
\[
\sigma(T_\theta;\lap)=
\begin{cases}
\Th(\D),&\lap\text{ is nuclear},\\
\Th(\overline\D),&\lap\text{ is non-nuclear}.
\end{cases}
\]
This completes the proof.
\end{proof}

\begin{corollary}\label{cor:spectral-parts}
Under the hypotheses of Theorem~\ref{thm:specG1},
\begin{enumerate}[label=\normalfont(\arabic*)]
\item
\[
\sigma_r(T_\theta;\lap)=\begin{cases}
\varnothing,&\theta=\theta_1e_1,\\
\Th(\Omega_A),&\theta\neq\theta_1e_1;
\end{cases}
\]
\item
\[
\sigma_c(T_\theta;\lap)=\begin{cases}
\varnothing,&\theta=\theta_1e_1,\\
\sigma(T_\theta;\lap)\setminus\Th(\Omega_A),&\theta\neq\theta_1e_1.
\end{cases}
\]
\end{enumerate}
\end{corollary}

\begin{proof}
The scalar case is immediate.
Suppose that $\Th$ is nonconstant.
For every $z\in\Omega_A$,
Lemmas~\ref{lem:geom-dual} and~\ref{lem:geom} give
$0\neq y^z\in(\lap)'$ and $T_\theta^t y^z=\Th(z)y^z$,
so $(\Th(z)I-T_\theta)(\lap)$ is contained in the proper closed hyperplane $\ker y^z$.
Since $\lambda I-T_\theta$ is injective for every $\lambda$ by
Proposition~\ref{prop:emptypt}, this yields
$
\Th(\Omega_A)\subseteq\sigma_r(T_\theta;\lap).
$
If $R_A=0$, then $r_A=0$ and
$
\Th(\Omega_A)=\{\theta_1\}
=\sigma(T_\theta;\lap),
$
so the assertions follow in this case.

Suppose that $R_A=1$ and take
$
\lambda\in
\sigma(T_\theta;\lap)\setminus\Th(\Omega_A).
$
By Theorem~\ref{thm:specG1},
$\lambda\in\Th(\overline\D)$.
Let $\zeta_1,\dots,\zeta_q$ be the distinct zeros of
$\lambda-\Th$ in $\overline\D$, with multiplicities
$d_1,\dots,d_q$.
Since $0\in\Omega_A$,
\[
\lambda\neq\Th(0),
\quad
\zeta_j\neq0,
\quad 1\leqslant j\leqslant q.
\]
Choose $1<r<R_\Th$ such that $\lambda-\Th$
has no additional zeros in $D_r$. Then
\[
\lambda-\Th(z)
=h(z)\prod_{j=1}^{q}(1-z/\zeta_j)^{d_j},
\]
where $h$ is analytic and zero-free on $D_r$.
Lemma~\ref{lem:analytic-kernel}, applied to $h$ and $1/h$,
gives a continuous Cauchy product operator $H$ with
continuous inverse. The coefficient identities give
\[
\lambda I-T_\theta
=H\prod_{j=1}^{q}A_{\zeta_j}^{d_j}.
\]

If $r_A=1$, then $\Omega_A=\D$.
Since $\lambda\notin\Th(\Omega_A)$, all the zeros satisfy
$|\zeta_j|=1$.
Proposition~\ref{prop:shift-resolvent}(3) therefore gives
\[
\overline{A_{\zeta_j}(\lap)}=\lap,
\quad 1\leqslant j\leqslant q.
\]
If $r_A=0$, the same conclusion holds for the unit-circle zeros,
while Proposition~\ref{prop:shift-resolvent}(4) gives it for
$0<|\zeta_j|<1$.

As in the proof of Lemma~\ref{lem:boundary-symbol}, a finite product of continuous dense-range operators has dense range, so
$
\overline{(\lambda I-T_\theta)(\lap)}=\lap.
$
The operator $\lambda I-T_\theta$ is injective, and its range is proper since $\lambda\in\sigma(T_\theta;\lap)$ and $\lap$ is Fr\'echet.
Thus $\lambda\in\sigma_c(T_\theta;\lap)$, proving both formulas.
\end{proof}

Table~\ref{tab:spectra} summarizes the spectral regimes of Theorem~\ref{thm:specG1} and Corollary~\ref{cor:spectral-parts} for nonconstant symbols $\Th$ with $R_\Th>R_A$ (for which $\sigma_{pt}(T_\theta;\lap)=\varnothing$).

\begin{table}[ht]
\centering
\caption{Spectra of $T_\theta$ on $\lap$ for nonconstant $\Th$ with $R_\Th>R_A$.}\label{tab:spectra}
\begin{tabular}{@{}lllllll@{}}
\toprule
$R_A$ & $r_A$ & $\lap$ & $\sigma^*(T_\theta;\lap)$ & $\sigma(T_\theta;\lap)$ & $\sigma_r(T_\theta;\lap)$ & $\sigma_c(T_\theta;\lap)$ \\
\midrule
$0$ & $0$ & nuclear     & $\{\theta_1\}$    & $\{\theta_1\}$    & $\{\theta_1\}$ & $\varnothing$ \\
$1$ & $0$ & nuclear     & $\Th(\overline\D)$ & $\Th(\D)$         & $\{\theta_1\}$ & $\Th(\D)\setminus\{\theta_1\}$ \\
$1$ & $1$ & nuclear     & $\Th(\overline\D)$ & $\Th(\D)$         & $\Th(\D)$      & $\varnothing$ \\
$1$ & $0$ & non-nuclear & $\Th(\overline\D)$ & $\Th(\overline\D)$ & $\{\theta_1\}$ & $\Th(\overline\D)\setminus\{\theta_1\}$ \\
$1$ & $1$ & non-nuclear & $\Th(\overline\D)$ & $\Th(\overline\D)$ & $\Th(\D)$      & $\Th(\overline\D)\setminus\Th(\D)$ \\
\bottomrule
\end{tabular}
\end{table}

\begin{corollary}\label{cor:spectral-mapping}
Let $R_\Th>R_A$. Then, for the $G_1$-space $\lap$, the following statements are true.
\begin{enumerate}[label=\normalfont(\arabic*)]
\item $\sigma(T_\theta;\lap)=\Th(\sigma(S;\lap))$.
\item $\sigma^*(T_\theta;\lap)=\Th(\sigma^*(S;\lap))$.
\end{enumerate}
\end{corollary}

\begin{proof}
Apply Theorem~\ref{thm:specG1} first to the symbol $z$ and then to $\Th$.
\end{proof}

\begin{corollary}\label{cor:evaluation-spectra}
Assume \eqref{eqn:widetildeEL} and $R_\Th>L$.
Then the Waelbroeck spectrum is $\Th(\overline D_L)$.
For a nonconstant symbol and $L=1$, the residual spectrum is $\Th(\D)$.
Its continuous spectrum is empty in the nuclear case and is
$\Th(\overline\D)\setminus\Th(\D)$ in the non-nuclear case.
For $L=0$, the ordinary and Waelbroeck spectra are $\{\theta_1\}$.
\end{corollary}

\begin{proof}
Lemma~\ref{lem:root-parameters}(4) gives $r_A=R_A=L\in\{0,1\}$.
Apply Theorem~\ref{thm:specG1} and Corollary~\ref{cor:spectral-parts}.
\end{proof}

\subsection{Sharpness and counterexamples}\label{subsec:spec-examples}

\begin{remark}\label{rem:open-spectrum}
For $a_n(i)=\exp(-i/n)$, the space is nuclear and $r_A=R_A=L=1$.
The shift therefore has $\sigma(S;\lap)=\D$ and
$\sigma^*(S;\lap)=\overline\D$.
For $a_n(i)=i^{-1/n}$, the space is non-nuclear and the same three
parameters equal one. Both spectra of the shift are $\overline\D$.
In both examples \eqref{eqn:widetildeEL} follows from the root test.
The set difference in Corollary~\ref{cor:evaluation-spectra} accounts
also for unit-circle symbol values that have an interior preimage.
\end{remark}

\begin{remark}\label{rem:ratio-root-example}
Let $a_n(i)=\exp(-\lfloor i/2\rfloor!/n)$.
The rows are summable and $a_n=a_{2n}^2$, while $L=1$ from the constant
adjacent pairs. Every upper root limit is zero, so $R_A=r_A=0$.
No positive geometric coefficient sequence is continuous, and
\eqref{eqn:widetildeEL} fails. The shift has both spectra $\{0\}$ by
Theorem~\ref{thm:specG1}.

This matrix also separates the shift from its square.
Writing $k=\lfloor i/2\rfloor$, one has for every $n$
\[
\frac{a_n(i+2)}{a_1(i)}
=\exp\!\left(k!\left(1-\frac{k+1}{n}\right)\right)
\xrightarrow[i]{}0.
\]
Thus $S^2$ is compact with common source one.
For any source $m$, taking target $2m$ and $i=2k$ gives
$a_{2m}(2k+1)/a_m(2k)=\exp(k!/(2m))$, which is unbounded.
Hence $S$ is not compact.
\end{remark}

\begin{remark}\label{rem:unequal-root-example}
There are nuclear matrices with $r_A=0$ and $R_A=1$.
Put $N_0=2$, $N_k=\lceil\exp(N_{k-1})\rceil$,
$\alpha_i=1$ for $i\leqslant2$, and
$\alpha_i=N_{k-1}^2$ for $N_{k-1}<i\leqslant N_k$.
Set $a_n(i)=\exp(-\alpha_i/n)$.
These weights satisfy the standing assumptions and $a_n=a_{2n}^2$.
The sum over the $k$-th block is at most
$2\exp(N_{k-1}-N_{k-1}^2/n)$, so every row is summable.
At the beginnings of the blocks the roots tend to zero; at the ends
they tend to one. Thus the stated root parameters hold.
The shift satisfies
\[
\sigma(S;\lap)=\D,\quad \sigma^*(S;\lap)=\overline\D,\quad
\sigma_r(S;\lap)=\{0\},\quad \sigma_c(S;\lap)=\D\setminus\{0\}.
\]
This realizes the second row of Table~\ref{tab:spectra}.
\end{remark}

\begin{proposition}\label{prop:zero-radius-example}
There exist a $G_1$-matrix $A$,
with $L=R_A=0$, and a kernel $\theta\in\lambda_1(A)$ such that
$
\theta_1=1,
\, R_\Th=0,
$
and, for every $p\in\{0\}\cup[1,\infty]$,
$
T_\theta\in\Lc(\lap)
$
and
$
0\in\sigma(T_\theta;\lap).
$
\end{proposition}

\begin{proof}
Let $j_1=4$ and $j_{k+1}=j_k^3$.
Define $a_n(i)=\exp(-\alpha_i/n)$, where
\[
\alpha_i=
\begin{cases}
i,&1\leqslant i<4,\\
j_k^4+j_k(i-j_k),&j_k\leqslant i<j_{k+1}.
\end{cases}
\]
For $j_k\leqslant i<j_{k+1}-1$,
$
\alpha_{i+1}-\alpha_i=j_k.
$
At the end of the $k$-th block,
\[
\alpha_{j_{k+1}}-\alpha_{j_{k+1}-1}
=j_k^{12}-2j_k^4+j_k^2+j_k
\geqslant j_k.
\]
Together with $\alpha_4-\alpha_3=253$, these identities give
$
\alpha_i\uparrow\infty
$
and $\alpha_{i+1}-\alpha_i\xrightarrow[i]{}\infty$.
Consequently,
$0<a_n(i+1)\leqslant a_n(i)\leqslant a_{n+1}(i)$,
$a_n(i)\xrightarrow[i]{}0$, and
$a_n(i)=a_{2n}(i)^2$.
Thus $A$ is a $G_1$-matrix.
Moreover, for every $n$,
\[
\frac{a_n(i+1)}{a_n(i)}
=\exp\!\left(-\frac{\alpha_{i+1}-\alpha_i}{n}\right)
\xrightarrow[i]{}0,
\]
so $L=0$.
For $j_k\leqslant i<j_{k+1}$,
\[
\frac{\alpha_i}{i}
=j_k+\frac{j_k^4-j_k^2}{i}
\geqslant j_k.
\]
Hence $\alpha_i/i\to\infty$, and
\[
a_n(i)^{1/i}
=\exp\!\left(-\frac{\alpha_i}{ni}\right)
\xrightarrow[i]{}0
\quad(n\in\N).
\]
Therefore $R_A=0$.
Define
\[
\theta_i=
\begin{cases}
1,&i=1,\\
-\exp(j_k^{7/2}),&i=j_k+1,\ k\in\N,\\
0,&\text{otherwise}.
\end{cases}
\]
Fix $n$. For all sufficiently large $k$,
\[
a_n(j_k+1)|\theta_{j_k+1}|
=\exp\!\left(j_k^{7/2}-\frac{j_k^4+j_k}{n}\right)
\leqslant\exp\!\left(-\frac{j_k^4}{2n}\right).
\]
Since $j_k\geqslant k$,
\[
\sum_k\exp\!\left(-\frac{j_k^4}{2n}\right)
\leqslant
\sum_k\exp\!\left(-\frac{k}{2n}\right)
<\infty.
\]
Thus
$
\norm{\theta}{1}{n}
=a_n(1)+\sum_k a_n(j_k+1)|\theta_{j_k+1}|
<\infty.
$
Since $n$ is arbitrary, $\theta\in\lambda_1(A)$.
Lemma~\ref{lem:weighted-young} gives
$T_\theta\in\Lc(\lap)$ at every order.
On the other hand,
$
|\theta_{j_k+1}|^{1/j_k}
=\exp(j_k^{5/2})
\xrightarrow[k]{}\infty,
$
so $R_\Th=0$.
In $\C[[z]]$, write
\[
F(z)=\sum_{k=1}^{\infty}\exp(j_k^{7/2})z^{j_k}.
\]
The formal symbol of $\theta$ is $1-F$, and its formal inverse is
\[
\Phi(z)
=\frac{1}{1-F(z)}
=\sum_{\ell=0}^{\infty}F(z)^\ell
=\sum_{i=1}^{\infty}\varphi_i z^{i-1}.
\]
Since $F$ has zero constant term, this formal sum is well-defined, and
all its coefficients are nonnegative. In particular,
\[
\varphi_{j_k^2+1}
=[z^{j_k^2}]\Phi(z)
\geqslant[z^{j_k^2}]F(z)^{j_k}
\geqslant\bigl(\exp(j_k^{7/2})\bigr)^{j_k}
=\exp(j_k^{9/2}).
\]
Since
$
j_k\leqslant j_k^2+1<j_k^3=j_{k+1},
$
we have
$
\alpha_{j_k^2+1}
=j_k^4+j_k^3-j_k^2+j_k.
$
Therefore
\[
a_1(j_k^2+1)\varphi_{j_k^2+1}
\geqslant
\exp\!\left(
j_k^{9/2}-j_k^4-j_k^3+j_k^2-j_k
\right)
\xrightarrow[k]{}\infty.
\]
Thus $\varphi\notin\lambda_\infty(A)$, and consequently
$\varphi\notin\lap$ at every order.
Since $\theta_1=1$, the equation $T_\theta x=e_1$
has the unique formal solution $x=\varphi$.
Hence $e_1\notin T_\theta(\lap)$ at every order, and
$0\in\sigma(T_\theta;\lap)$.
\end{proof}

\begin{proposition}\label{prop:critical-unit-radius}
There exist a nuclear $G_1$-matrix $A$ satisfying~\eqref{eqn:widetildeEL} with $r_A=R_A=L=1$ and a kernel $\theta\in\laone$ whose symbol $\Th$ is bounded and zero-free on $\D$, has $R_\Th=1$, and satisfies
\[
T_\theta\in\Lc(\lap)\quad\text{and}\quad 0\in\sigma(T_\theta;\lap)\setminus\Th(\D)
\]
for every $p\in\{0\}\cup[1,\infty]$.
\end{proposition}

\begin{proof}
Take $a_n(i)=\exp(-\log^2(i+1)/n)$ and
\[
\Th(z)=\exp\!\left(-\frac{1+z}{1-z}\right).
\]
Every row is eventually bounded by $i^{-2}$, its roots tend to one,
and its consecutive ratios tend to one. Thus $A$ is a nuclear $G_1$-matrix with
$a_n=a_{2n}^2$ and $r_A=R_A=L=1$, and~\eqref{eqn:widetildeEL} holds by the root test.
The identity $\operatorname{Re}((1+z)/(1-z))=(1-|z|^2)/|1-z|^2>0$
shows that $\Th$ is bounded by one and zero-free on $\D$, while
its essential singularity at $z=1$ gives $R_\Th=1$. Its coefficients $\theta_i$ have modulus at most one by
Cauchy's estimates, so $\theta\in\laone$ and $T_\theta\in\Lc(\lap)$
at every order by Lemma~\ref{lem:weighted-young}.

Expanding $1/\Th(z)=e\exp(2z/(1-z))$ gives positive formal inverse coefficients $\varphi_i$.
For degree $j\geqslant1$,
\[
\varphi_{j+1}=e\sum_{k=1}^{j}\frac{2^k}{k!}
\binom{j-1}{k-1}.
\]
Choose $k=\lfloor2\log j\rfloor$. For large $j$, the product formula
for the binomial coefficient gives
$\binom{j-1}{k-1}\geqslant(j/2)^{k-1}/(k-1)!$.
Using also $k!\leqslant k^k$ gives
\[
\varphi_{j+1}\geqslant
\frac{2e\,j^{k-1}}{k!(k-1)!},\quad
\log\varphi_{j+1}\geqslant
2(\log j)^2-O(\log j\log\log j).
\]
Thus $a_1(j+1)\varphi_{j+1}\xrightarrow[j]{}\infty$.
The unique formal solution $\varphi$ of $T_\theta x=e_1$ lies outside $\lap$, so $0\in\sigma(T_\theta;\lap)$,
whereas $0\notin \Th(\D)$.
\end{proof}

\subsection{Boundary regularity at the critical unit radius}\label{subsec:critical-boundary}

In Proposition~\ref{prop:critical-unit-radius}, the symbol has an essential singularity at $z=1$ and does not extend continuously to $\overline\D$. Let $A(\D)$ denote the disk algebra of functions analytic on $\D$ and continuous on $\overline\D$, equipped with $\|\Th\|_\infty=\sup_{z\in\overline\D}|\Th(z)|$. We next examine the critical regime $R_A=1$ when $\Th$ belongs to $A(\D)$ or to the analytic Wiener algebra ($\theta\in\ell^1$).

\begin{theorem}\label{thm:critical-positive}
Let $A$ be a $G_1$-matrix with $R_A=1$, and let $p\in\{0\}\cup[1,\infty]$.
\begin{enumerate}[label=\normalfont(\arabic*)]
\item Suppose that $\limsup_{i\to\infty}a_n(i)^{1/i}<1$ for every $n\in\N$. Then $\lap$ is nuclear, and for every $\theta\in\C^\N$ with $R_\Th\geqslant 1$, we have $\theta\in\laone$, $T_\theta\in\Lc(\lap)$, and
\[
\sigma(T_\theta;\lap)=\Th(\D).
\]
If, in addition, $\Th\in A(\D)$, then $\sigma^*(T_\theta;\lap)=\Th(\overline\D)$.

\item For every $\theta\in\ell^1$, we have $T_\theta\in\Lc(\lap)$,
\[
\Th(\D)\subseteq\sigma(T_\theta;\lap)\subseteq\Th(\overline\D),\quad\text{and}\quad
\sigma^*(T_\theta;\lap)=\Th(\overline\D).
\]

\item Suppose that $\Th\in A(\D)$, and assume either that $\lap$ is nuclear or that $p=2$. Then $T_\theta\in\Lc(\lap)$,
\[
\Th(\D)\subseteq\sigma(T_\theta;\lap)\subseteq\Th(\overline\D),\quad\text{and}\quad
\sigma^*(T_\theta;\lap)=\Th(\overline\D).
\]
\end{enumerate}
\end{theorem}

\begin{proof}
If $\Th\equiv\theta_1$, then $T_\theta=\theta_1 I$, so $\sigma(T_\theta;\lap)=\sigma^*(T_\theta;\lap)=\{\theta_1\}=\Th(\D)=\Th(\overline\D)$. We may therefore assume throughout the spectral arguments below that $\Th$ is nonconstant.

(1) Put $\rho_n=\limsup_{i\to\infty}a_n(i)^{1/i}<1$. The root test gives $\sum_{i=1}^\infty a_n(i)<\infty$ for every $n$, so $\lap$ is nuclear by Lemma~\ref{lem:nuclear-criteria}. Let $H(z)=\sum_{j\geqslant 1}\chi_j z^{j-1}$ be any power series with $R_H\geqslant 1$. Then $\limsup_{j\to\infty}|\chi_j|^{1/j}\leqslant 1$. For each $n$, choose $q\in(\rho_n,1)$ and $\varepsilon>0$ with $q(1+\varepsilon)<1$; then $(a_n(j)|\chi_j|)^{1/j}\leqslant q(1+\varepsilon)<1$ for all sufficiently large $j$, so $\chi\in\laone$ and $T_\chi\in\Lc(\lap)$ by Lemma~\ref{lem:weighted-young}.

Applying this to $\theta$ gives $\theta\in\laone$ and $T_\theta\in\Lc(\lap)$. If $\lambda\notin\Th(\D)$, then $\Phi(z)=(\lambda-\Th(z))^{-1}$ is analytic on $\D$, so $R_\Phi\geqslant 1$; its coefficient sequence $\varphi$ therefore lies in $\laone$, and $T_\varphi\in\Lc(\lap)$ is the inverse of $\lambda I-T_\theta$. Conversely, if $\lambda=\Th(\zeta)$ with $\zeta\in\D$, then $h(z)=(\lambda-\Th(z))/(z-\zeta)$ has radius of convergence at least $1$, so its coefficient sequence defines $H\in\Lc(\lap)$ satisfying $\lambda I-T_\theta=B_\zeta H=HB_\zeta$, where $B_\zeta=S-\zeta I$. As in the proof of Theorem~\ref{thm:specG1}, invertibility of $\lambda I-T_\theta$ would force invertibility of $B_\zeta$, contradicting $R_A=1$ by Proposition~\ref{prop:shift-resolvent}(4) when $\zeta\neq 0$ and $e_1\notin S(\lap)$ when $\zeta=0$. Hence $\sigma(T_\theta;\lap)=\Th(\D)$. The final assertion in (1) follows from (3).

(2) Let $\theta\in\ell^1$. Corollary~\ref{cor:l1compact}(1) gives $T_\theta\in\Lc(\lap)$. With Cauchy convolution, $(\ell^1,*,\|\cdot\|_1)$ is a commutative unital Banach algebra with unit $e_1$ and generator $e_2$ satisfying $\|e_2\|_1=1$ and $e_2^{*(j-1)}=e_j$ for $j\geqslant 1$. Every nonzero multiplicative linear functional $\gamma$ on $(\ell^1,*)$ is determined by $\zeta=\gamma(e_2)\in\overline\D$ via $\gamma(\eta)=\sum_{j=1}^\infty \eta_j\zeta^{j-1}$, and conversely each $\zeta\in\overline\D$ defines such a functional. By Gelfand's theorem~\cite[Chapter~11]{Rudin1991}, for $\lambda_0\notin\Th(\overline\D)$ the element $\lambda_0 e_1-\theta$ has an inverse $\psi_0\in\ell^1$. For $|\mu-\lambda_0|<(2\|\psi_0\|_1)^{-1}$, put $u_\mu=(\lambda_0-\mu)\psi_0$; then $\|u_\mu\|_1<1/2$, and the series
\[
\varphi^\mu:=\psi_0*\sum_{k=0}^\infty u_\mu^{*k}\in\ell^1
\]
gives the inverse of $\mu e_1-\theta$ in $(\ell^1,*)$ with $\|\varphi^\mu\|_1\leqslant 2\|\psi_0\|_1$. Corollary~\ref{cor:l1compact}(1) yields $(\mu I-T_\theta)^{-1}=T_{\varphi^\mu}$ with
\[
\norm{T_{\varphi^\mu}x}{p}{n}\leqslant 2\|\psi_0\|_1\norm{x}{p}{n},\quad x\in\lap,\ n\in\N,
\]
so $\lambda_0\in\rho^*(T_\theta;\lap)$ and $\sigma^*(T_\theta;\lap)\subseteq\Th(\overline\D)$.

On the other hand, for $\lambda=\Th(\zeta)$ with $\zeta\in\D$, put $\chi_k=-\sum_{j=k+1}^\infty\theta_j\zeta^{j-1-k}$ for $k\geqslant 1$. Then
\[
\sum_{k=1}^\infty|\chi_k|
\leqslant\sum_{j=2}^\infty|\theta_j|\sum_{k=1}^{j-1}|\zeta|^{j-1-k}
\leqslant\frac{1}{1-|\zeta|}\sum_{j=2}^\infty|\theta_j|<\infty,
\]
so $\chi\in\ell^1$ and $H:=T_\chi\in\Lc(\lap)$. Direct comparison of coefficients gives $\lambda I-T_\theta=B_\zeta H=HB_\zeta$, which as above implies $\lambda\in\sigma(T_\theta;\lap)$. Thus $\Th(\D)\subseteq\sigma(T_\theta;\lap)$. Continuity of $\Th$ on $\overline\D$ and closedness of $\sigma^*(T_\theta;\lap)$ give
\[
\Th(\overline\D)=\overline{\Th(\D)}
\subseteq\overline{\sigma(T_\theta;\lap)}
\subseteq\sigma^*(T_\theta;\lap)
\subseteq\Th(\overline\D),
\]
proving both assertions in (2).

(3) For any $H(z)=\sum_{j\geqslant 1}\chi_j z^{j-1}\in A(\D)$, Proposition~\ref{prop:hilbert-symbol} gives $T_\chi\in\Lc(\lambda_2(A))$ with $\norm{T_\chi x}{2}{n}\leqslant\|H\|_\infty\norm{x}{2}{n}$. When $\lap$ is nuclear, Cauchy's estimates give $|\chi_j|\leqslant\|H\|_\infty$ for all $j\geqslant 1$, so $\norm{\chi}{1}{m}\leqslant\|H\|_\infty\sum_{j=1}^\infty a_m(j)<\infty$; Lemma~\ref{lem:weighted-young} then gives, for each $n$, an index $m>n$ and $K_n>0$ independent of $H$ such that $\norm{T_\chi x}{p}{n}\leqslant K_n\|H\|_\infty\norm{x}{p}{m}$.

Applying these bounds to $H=\Th$ gives $T_\theta\in\Lc(\lap)$. If $\lambda_0\notin\Th(\overline\D)$ and $d=\min_{z\in\overline\D}|\lambda_0-\Th(z)|>0$, then for $|\mu-\lambda_0|<d/2$ the functions $F_\mu=(\mu-\Th)^{-1}\in A(\D)$ satisfy $\|F_\mu\|_\infty\leqslant 2/d$, so the corresponding inverses $(\mu I-T_\theta)^{-1}$ are equicontinuous on $|\mu-\lambda_0|<d/2$. Hence $\sigma^*(T_\theta;\lap)\subseteq\Th(\overline\D)$. For $\lambda=\Th(\zeta)$ with $\zeta\in\D$, the quotient $h(z)=(\lambda-\Th(z))/(z-\zeta)$ ($z\neq\zeta$), $h(\zeta)=-\Th'(\zeta)$, belongs to $A(\D)$ and yields $\lambda I-T_\theta=B_\zeta H=HB_\zeta$ with $H\in\Lc(\lap)$, whence $\Th(\D)\subseteq\sigma(T_\theta;\lap)$. Taking closures as in (2) completes the proof.
\end{proof}

\begin{remark}\label{rem:disk-algebra-breakdown}
In Theorem~\ref{thm:critical-positive}(3), the nuclearity or $p=2$ assumption cannot be dropped: for the non-nuclear matrix $a_n(i)=i^{-1/n}$ ($R_A=1$) and $p\in\{0,1,\infty\}$, the Rudin--Shapiro symbol $F$ constructed in Proposition~\ref{prop:cancellation-example} converges uniformly on $\overline\D$, hence belongs to $A(\D)$ with $R_F=1$, whereas $T_\theta\notin\Lc(\lap)$.
\end{remark}

We finish this section by showing that, even for symbols in the Wiener algebra ($\theta\in\ell^1$), neither the nuclear nor the non-nuclear formula for the ordinary spectrum in Theorem~\ref{thm:specG1}(3) extends to $R_\Th=R_A=1$.

\begin{theorem}\label{thm:wiener-breakdown}
Let $p\in\{0\}\cup[1,\infty]$.
\begin{enumerate}[label=\normalfont(\arabic*)]
\item For the nuclear $G_1$-matrix $a_n(i)=\exp(-\log^2(i+1)/n)$, there exists $\theta\in\ell^1$ with $R_\Th=1$ such that
\[
0\in\sigma(T_\theta;\lap)\setminus\Th(\D).
\]

\item For the non-nuclear $G_1$-matrix $a_n(i)=i^{-1/n}$, there exists $\theta\in\ell^1$ with $R_\Th=1$ such that
\[
0\in\Th(\overline\D)\setminus\sigma(T_\theta;\lap),
\]
and $\sigma(T_\theta;\lap)$ is not closed in $\C$.
\end{enumerate}
\end{theorem}

\begin{proof}
(1) Using the principal branch of the logarithm on $\C\setminus(-\infty,0]$, define
\[
\Th(z)=\exp\!\bigl(-(1-z)^{-1/2}\bigr),\quad z\in\overline\D\setminus\{1\},\qquad \Th(1)=0.
\]
For $z\in\overline\D\setminus\{1\}$, we have $\operatorname{Re}(1-z)>0$, hence $|\arg(1-z)|<\pi/2$ and
\[
\operatorname{Re}\bigl((1-z)^{-1/2}\bigr)\geqslant\frac{1}{\sqrt{2}}|1-z|^{-1/2}>0.
\]
Thus $\Th\in A(\D)$, $\Th$ has no zeros in $\D$, and $0=\Th(1)\in\Th(\overline\D)\setminus\Th(\D)$. On $\D$,
\[
\Th''(z)=\left(-\frac{3}{4}(1-z)^{-5/2}+\frac{1}{4}(1-z)^{-3}\right)\exp\!\bigl(-(1-z)^{-1/2}\bigr).
\]
Putting $t=|1-z|^{-1/2}>0$ gives $|\Th''(z)|\leqslant(\frac{3}{4}t^5+\frac{1}{4}t^6)e^{-t/\sqrt{2}}$, which is bounded on $\D$ by a constant $M>0$. Cauchy's estimates on $|z|=r<1$, followed by $r\uparrow 1$, yield $|\theta_j|\leqslant M/((j-1)(j-2))$ for $j\geqslant 3$, so $\theta\in\ell^1$. Since $(1-x)^{-m}\Th(x)\to 0$ as $x\uparrow 1$ for every $m\in\N$ while $\Th(0)=e^{-1}\neq 0$, $\Th$ has no analytic continuation to $z=1$; hence $R_\Th=1$.

On $\D$, the reciprocal $\Phi(z)=1/\Th(z)=\sum_{k=0}^\infty(1-z)^{-k/2}/k!$ has nonnegative Taylor coefficients $\varphi_i$. For $j\geqslant 8$, set $r=\lfloor(j/8)^{1/3}\rfloor\geqslant 1$. Retaining the term $k=2r$ and using $(2r)!\leqslant 4^r r^{2r}$, $(r-1)!\leqslant r^r$, and $4r^3\leqslant j/2$, we obtain
\[
\varphi_{j+1}\geqslant\frac{1}{(2r)!}\binom{j+r-1}{r-1}
\geqslant\frac{j^{r-1}}{(2r)!(r-1)!}
\geqslant\frac{1}{j}\left(\frac{j}{4r^3}\right)^r
\geqslant\frac{2^r}{j}.
\]
Since $r>\frac{1}{2}j^{1/3}-1$, we have
\[
a_1(j+1)\varphi_{j+1}
\geqslant\frac{1}{j}\,2^{\frac{1}{2}j^{1/3}-1}\exp\!\bigl(-\log^2(j+2)\bigr)
\xrightarrow[j]{}\infty.
\]
Hence $\varphi\notin\lap$, the equation $T_\theta x=e_1$ has no solution in $\lap$, and $0\in\sigma(T_\theta;\lap)\setminus\Th(\D)$.

(2) Let $a_n(i)=i^{-1/n}$, so $\lap$ is non-nuclear and $R_A=1$. With the principal branch of $\operatorname{Log}$ on $\C\setminus(-\infty,0]$, define
\[
\Th(z)=\frac{1}{2-\operatorname{Log}(1-z)},\quad z\in\overline\D\setminus\{1\},\qquad \Th(1)=0.
\]
For $z\in\overline\D\setminus\{1\}$, $|1-z|\leqslant 2$ gives $\operatorname{Re}(2-\operatorname{Log}(1-z))=2-\log|1-z|\geqslant 2-\log 2>1$, and $2-\log|1-z|\to\infty$ as $z\to 1$. Hence $\Th\in A(\D)$, $\Th$ is zero-free on $\overline\D\setminus\{1\}$, and $0=\Th(1)\in\Th(\overline\D)\setminus\Th(\D)$.

For $z\in\D$, we have the Laplace representation
\[
\Th(z)=\int_0^\infty e^{-2t}(1-z)^t\,dt,\qquad (1-z)^t=\sum_{k=0}^\infty c_k(t)z^k,\quad c_k(t)=(-1)^k\binom{t}{k}.
\]
Write $t=m+\alpha$ with $m=\lfloor t\rfloor$ and $\alpha\in[0,1)$, so $(1-z)^t=(1-z)^m(1-z)^\alpha$. The coefficient sequence of $(1-z)^m$ has $\ell^1$-norm $2^m$. For $\alpha=0$, $(1-z)^\alpha=1$; for $0<\alpha<1$, $(1-z)^\alpha=1-\sum_{k=1}^\infty b_k z^k$ with $b_k>0$ and $\sum_{k=1}^\infty b_k=\lim_{r\uparrow 1}(1-(1-r)^\alpha)=1$, giving $\ell^1$-norm $2$. Submultiplicativity of $(\ell^1,*)$ yields $\sum_{k=0}^\infty|c_k(t)|\leqslant 2\cdot 2^m\leqslant 2e^{t\log 2}$ for all $t\geqslant 0$. Since $2-\log 2>0$, Fubini's theorem gives $\theta_{k+1}=\int_0^\infty e^{-2t}c_k(t)\,dt$ for $k\geqslant 0$ and
\[
\|\theta\|_1\leqslant\int_0^\infty e^{-2t}\sum_{k=0}^\infty|c_k(t)|\,dt
\leqslant\frac{2}{2-\log 2}<\infty.
\]
Moreover, $(1-x)^{-1}\Th(x)=((1-x)(2-\log(1-x)))^{-1}\to\infty$ as $x\uparrow 1$, so $\Th$ is not analytic at $z=1$ and $R_\Th=1$.

On $\D$, $\Phi(z)=1/\Th(z)=2-\operatorname{Log}(1-z)=2+\sum_{j=1}^\infty z^j/j$. Thus the formal inverse kernel of $T_\theta$ is $\varphi=(2,1,1/2,1/3,\dots)$. Although $\varphi\notin\ell^1$, for every $n\in\N$ we have
\[
\norm{\varphi}{1}{n}=2a_n(1)+\sum_{j=1}^\infty\frac{(j+1)^{-1/n}}{j}
\leqslant 2+\sum_{j=1}^\infty j^{-1-1/n}<\infty,
\]
so $\varphi\in\laone$. Lemma~\ref{lem:weighted-young} and Proposition~\ref{prop:invertG1} show that $T_\theta$ is a topological isomorphism on $\lap$ (whose inverse shifts the seminorm index), whence $0\notin\sigma(T_\theta;\lap)$. Finally, Theorem~\ref{thm:critical-positive}(2) gives $\Th(\D)\subseteq\sigma(T_\theta;\lap)$; since $\Th(r)\in\Th(\D)$ for $0<r<1$ and $\lim_{r\uparrow 1}\Th(r)=0$, we obtain $0\in\overline{\sigma(T_\theta;\lap)}\setminus\sigma(T_\theta;\lap)$, so $\sigma(T_\theta;\lap)$ is not closed.
\end{proof}

\section{Dynamical Properties}\label{sec:dyn}

An operator $T\in\Lc(\lap)$ is called \emph{power bounded} if the
family $\{T^k:k\geqslant 0\}$ is equicontinuous, that is, for
each $n$ there exist $m\geqslant n$ and $C>0$, independent of $k$,
such that
\[
  \norm{T^k x}{p}{n}\leqslant C\norm{x}{p}{m},
  \quad x\in\lap,\ k\geqslant 0.
\]
The \emph{Cesàro means} of $T$ are the operators
\[
  T^{[k]}=\frac{1}{k}\sum_{j=1}^{k}T^j,
  \quad k\geqslant 1.
\]
The operator $T$ is \emph{mean ergodic} if $T^{[k]}$
converges pointwise on $\lap$, and \emph{uniformly mean ergodic}
if $T^{[k]}$ converges in $\Lc_b(\lap)$.

\begin{proposition}\label{prop:power-row}
Let $A$ be a $G_1$-matrix,
let $p\in\{0\}\cup[1,\infty]$, and let $\theta\in\C^\N$.
Then the following statements hold.
\begin{enumerate}[label=\normalfont(\arabic*)]
\item $T_\theta$ is a continuous power bounded operator on $\lap$
if and only if, for every $n$, there exists $m\geqslant n$ such that
\[
\sup_{k\geqslant0,\,N\geqslant1}
\nu_p(B_N^{n,m}(\theta^{*k}))<\infty.
\]

\item If $p\in\{0,1,\infty\}$, then $T_\theta$ is a continuous
power bounded operator on $\lap$ if and only if
$(\theta^{*k})_{k\geqslant0}$ is bounded in $\laone$.

\item If $(\theta^{*k})_{k\geqslant0}$ is bounded in $\laone$,
then $T_\theta$ is a continuous power bounded operator on $\lap$.
\end{enumerate}
\end{proposition}

\begin{proof}
For (1), apply the finite-section argument of
Theorem~\ref{thm:contG1} to the family
$(T_{\theta^{*k}})_{k\geqslant0}$, using
$T_\theta^k=T_{\theta^{*k}}$.
Equicontinuity is equivalent to choosing, for each target index,
one source index and one bound for the whole family.

For (3), Lemma~\ref{lem:weighted-young} gives, for every $n$,
some $m>n$ and $C>0$ such that
\[
\norm{T_{\theta^{*k}}x}{p}{n}
\leqslant
C \norm{\theta^{*k}}{1}{m}\norm{x}{p}{m},
\quad k\geqslant0,\,x\in\lap.
\]
Boundedness of the kernels therefore gives equicontinuity.
In particular, $T_\theta$ is continuous, and the convolution
identities show that it is power bounded.

For (2), sufficiency follows from (3).
At order one, necessity follows by applying the equicontinuous
family $(T_\theta^k)_{k\geqslant0}$ to $e_1$.

At orders zero and infinity, fix $n$ and choose $m>n$ and $C>0$
such that $a_n\leqslant C a_m^2$.
By (1) and the absolute row-norm formula, there exist $r\geqslant m$
and $C_m>0$ such that
\[
a_m(i)\sum_{j=1}^{i}|(\theta^{*k})_j|
\leqslant
a_r(1)
\sum_{j=1}^{i}|(\theta^{*k})_j|
\frac{a_m(i)}{a_r(i-j+1)}
\leqslant a_r(1)C_m
\]
for all $i$ and $k$.
The Abel estimate in the proof of
Lemma~\ref{lem:partial-sums} consequently gives
\[
\norm{\theta^{*k}}{1}{n}
\leqslant
2C a_r(1)C_m a_m(1),
\quad k\geqslant0.
\]
Since $n$ was arbitrary, the kernels are bounded in $\laone$.
\end{proof}

\begin{proposition}\label{prop:pb-necessary}
Let $A$ be a $G_1$-matrix,
let $p\in\{0\}\cup[1,\infty]$, and let $T_\theta\in\Lc(\lap)$ be power bounded.
\begin{enumerate}[label=\normalfont(\arabic*)]
\item If $R_\Th>R_A$, then $\sup_{|z|\leqslant R_A}|\Th(z)|\leqslant 1$.
\item If $r_A=1$, then $R_\Th\geqslant 1$ and $\sup_{z\in\D}|\Th(z)|\leqslant 1$.
\end{enumerate}
\end{proposition}

\begin{proof}
(1) For every $n$, power boundedness gives $m\geqslant n$ and
$C_n>0$ such that
$\norm{T_\theta^kx}{p}{n}\leqslant C_n \norm{x}{p}{m}$ for all $k\geqslant0$
and $x\in\lap$.
For $|\mu|>1$, completeness and these estimates give
\[
R_\mu x:=\sum_{k=0}^{\infty}\mu^{-k-1}T_\theta^kx,
\quad
\norm{R_\mu x}{p}{n}\leqslant
\frac{C_n}{|\mu|-1}\norm{x}{p}{m}.
\]
The finite geometric identities yield
$(\mu I-T_\theta)R_\mu=R_\mu(\mu I-T_\theta)=I$.
For each $s>1$, the displayed estimates are uniform over
$|\mu|\geqslant s$.
Thus every $\mu$ with $|\mu|>1$ belongs to
$\rho^*(T_\theta;\lap)$, and
$\sigma^*(T_\theta;\lap)\subseteq\overline\D$.
Theorem~\ref{thm:specG1}(2) gives
$\Th(\overline D_{R_A})\subseteq\overline\D$,
proving (1).

(2) If $r_A=1$, then $\Th$ is analytic on $\D$ by
Lemma~\ref{lem:Theta-analytic}(2). For every $z\in\D$,
Lemmas~\ref{lem:geom-dual} and~\ref{lem:geom} give
$y^z\in(\lap)'$ and
$\langle T_\theta^ke_1,y^z\rangle=\Th(z)^k$.
Boundedness of the orbit $(T_\theta^k e_1)_{k\geqslant 0}$ implies $|\Th(z)|\leqslant 1$.
\end{proof}

\begin{theorem}\label{thm:pb-hilbert}
Let $A$ be a $G_1$-matrix with $r_A=1$ (in particular, if $L>0$ and \eqref{eqn:widetildeEL} holds), and let $\theta\in\C^\N$. Then $T_\theta$ defines a continuous power bounded operator on $\lambda_2(A)$ if and only if $R_\Th\geqslant 1$ and
\[
\sup_{z\in\D}|\Th(z)|\leqslant 1.
\]
\end{theorem}

\begin{proof}
Necessity follows from Proposition~\ref{prop:pb-necessary}(2), and sufficiency follows from Proposition~\ref{prop:hilbert-symbol}.
\end{proof}

\begin{remark}\label{rem:pb-remarks}
Proposition~\ref{prop:cancellation-example} provides a symbol with $R_\Th=1$ and $\|\Th\|_\infty\leqslant 1$ on $a_n(i)=i^{-1/n}$ ($r_A=1$) for which $T_\theta$ is power bounded on $\lambda_2(A)$ while failing to be continuous on $\lao$ and $\laone$. Conversely, for any $G_1$-matrix $A$, every kernel $\theta\in\ell^1$ with $\|\theta\|_1\leqslant 1$ defines a power bounded operator on $\lap$ at every order by Corollary~\ref{cor:l1compact}(1).
\end{remark}

\begin{lemma}\label{lem:power-stability}
Let $A$ be a $G_1$-matrix,
let $p\in\{0\}\cup[1,\infty]$, and let
$T_\theta\in\Lc(\lap)$ be power bounded and non-scalar.
Then $|\theta_1|<1$ and
$T_\theta^k\xrightarrow[k]{}0$ in $\Lc_b(\lap)$.
\end{lemma}

\begin{proof}
Put $\alpha=\theta_1$, $r=\min\{j\geqslant2:\theta_j\neq0\}$, and
$\beta=\theta_r$. The first coordinate of $T_\theta^ke_1$ gives
$|\alpha|\leqslant1$. If $|\alpha|=1$, its $r$-th coordinate is
$k\beta\alpha^{k-1}$, contradicting boundedness.
Thus $|\alpha|<1$.
For each $i$, the leading $i\times i$ matrix is $\alpha I+N_i$, where
$N_i$ is strictly lower triangular and hence $N_i^i=0$.
If $\alpha=0$ its powers eventually vanish. Otherwise
\[
(\alpha I+N_i)^k
=\sum_{j=0}^{\min\{k,i-1\}}\binom{k}{j}\alpha^{k-j}N_i^j
\xrightarrow[k]{}0.
\]
Every orbit therefore converges coordinatewise to zero.
It is bounded and relatively compact in $\lap$.
Every cluster point has all coordinates zero, so compactness and
metrizability give $T_\theta^kx\xrightarrow[k]{}0$ in $\lap$.

Let $B\subset \lap$ be bounded. For a target $n$, equicontinuity gives
$m,C$ with $\norm{T_\theta^kx}{p}{n}\leqslant C \norm{x}{p}{m}$ for every $k$.
The compact closure of $B$ has a finite $\norm{\cdot}{p}{m}$-net
$x_1,\dots,x_q$ of radius $\varepsilon/(2C)$.
For large $k$ every net point has output norm less than $\varepsilon/2$.
For $x\in B$ choose such a point and use
\[
\norm{T_\theta^kx}{p}{n}
\leqslant C \norm{x-x_\nu}{p}{m}+\norm{T_\theta^kx_\nu}{p}{n}<\varepsilon.
\]
This proves convergence in $\Lc_b(\lap)$.
\end{proof}

\begin{theorem}\label{thm:ume}
Let $A$ be a $G_1$-matrix,
let $p\in\{0\}\cup[1,\infty]$, and let
$T_\theta\in\Lc(\lap)$ be power bounded.
Then the following statements hold.
\begin{enumerate}[label=\normalfont(\arabic*)]
\item $T_\theta$ is uniformly mean ergodic.
\item If $T_\theta\neq I$, then $\ker(I-T_\theta)=\{0\}$.
\item If $T_\theta\neq I$, then $T_\theta^{[k]}\xrightarrow[k]{}0$ in $\Lc_b(\lap)$.
\item If $T_\theta\neq I$, then $\overline{(I-T_\theta)(\lap)}=\lap$.
\end{enumerate}
\end{theorem}

\begin{proof}
For a non-scalar kernel, Lemma~\ref{lem:power-stability} gives convergence
of the powers and hence of their Cesàro means to zero in $\Lc_b(\lap)$.
For $T_\theta=\alpha I$, power boundedness gives $|\alpha|\leqslant1$.
If $\alpha=1$, the means equal $I$. Otherwise
\[
T_\theta^{[k]}=\frac{\alpha(1-\alpha^k)}{k(1-\alpha)}I
\xrightarrow[k]{}0\quad\text{in }\Lc_b(\lap).
\]
This proves (1) and (3). Assertion (1) also follows from
\cite[Proposition~2.8]{ABR2009}; see also
\cite[Theorem~2.5]{KalmesSantacreu2023}.
For non-scalar kernels the fixed-space assertion uses
Proposition~\ref{prop:emptypt}(2); the scalar case is direct.
For $T_\theta\neq I$ and $x\in \lap$,
\[
x-T_\theta^{[k]}x
=(I-T_\theta)\left(\frac1k\sum_{j=1}^{k}
\sum_{\ell=0}^{j-1}T_\theta^\ell x\right).
\]
The left side converges to $x$ by (3), proving (4).
\end{proof}

An operator is \emph{supercyclic} if some projective orbit
$\{cT^kx:c\in\C,\ k\geqslant0\}$ is dense, and \emph{hypercyclic} if some
orbit $\{T^kx:k\geqslant0\}$ is dense; see~\cite{BayartMatheron2009}.

\begin{theorem}\label{thm:nosuper}
Every continuous Cauchy product operator on the $G_1$-space $\lap$ fails to be supercyclic.
In particular, it fails to be hypercyclic.
\end{theorem}

\begin{proof}
For a scalar kernel, every projective orbit is in a closed
one-dimensional subspace, whereas $\lap$ contains $c_{00}$ and is
infinite-dimensional.
For a non-scalar kernel, put $\alpha=\theta_1$,
$r=\min\{j\geqslant2:\theta_j\neq0\}$, and $\beta=\theta_r\neq0$.
The continuous surjection $\pi:\lap\to\C^2$, $\pi x=(x_1,x_r)$,
intertwines $T_\theta$ with
\[
J=\begin{pmatrix}\alpha&0\\\beta&\alpha\end{pmatrix}.
\]
A dense projective orbit would give one for $J$.
If $\alpha=0$, then $J^2=0$ and each projective orbit is contained in
at most two lines. Suppose $\alpha\neq0$.
If $w_1=0$, its orbit stays in that coordinate line.
Otherwise
$
J^kw=(\alpha^kw_1,\alpha^kw_2+k\beta\alpha^{k-1}w_1).
$
For nonzero scalar multiples the second-to-first coordinate ratio is
$w_2/w_1+k\beta/\alpha$.
This arithmetic progression is not dense in $\C$.
A dense projective orbit would give dense ratios on the open set with
nonzero first coordinate, a contradiction.
Hypercyclicity implies supercyclicity, giving the final assertion.
\end{proof}

\bibliographystyle{plain}
\bibliography{cauchy_sss}
\end{document}